\documentclass[10pt]{amsart}
\usepackage[utf8]{inputenc}
\usepackage{bm}
\usepackage{fontenc}
\usepackage{amsfonts}
\usepackage{amssymb}
\usepackage{amsmath}
\usepackage{amsthm}\usepackage{mathtools}
\usepackage{enumerate}
\usepackage{hyperref}\usepackage{enumitem}
\usepackage{mathrsfs}
\usepackage{tikz}\usetikzlibrary{calc}
\usepackage{marginnote}
\usepackage{xcolor,enumitem}
\usepackage{soul}\usepackage{tikz}
\usepackage[all,cmtip]{xy}
\usepackage{tikz,tikz-cd}

\newcommand{\Z}{\mathbb{Z}}

\newcommand{\N}{\mathbb{N}}
\newcommand{\C}{\mathbb{C}}

\newcommand{\cE}{\mathcal{E}}

\newcommand{\eps}{\varepsilon}

\newcommand{\SOTh}{\mathrm{SOT}\text{-}}

\newcommand{\NN}{\mathbb{N}}

\newcommand{\er}{\mathbb{R}}

\newcommand{\cstu}{\mathrm{C}^*_u}

\newcommand{\cstql}{\mathrm{C}^*_{ql}}

\newtheorem*{rigprob*}{Rigidity Problem for uniform Roe Algebras}
\newtheorem*{rigprobcorona*}{Rigidity Problem for uniform Roe Coronas}
\numberwithin{equation}{section}

\newcommand{\propg}{\mathrm{prop}}

\newcommand{\cstar}{$\mathrm{C}^*$}

\newcommand{\cF}{\mathcal{F}}

\newcommand{\cB}{\mathcal{B}}

\newcommand{\R}{\mathbb{R}}

\newtheorem{theorem}{Theorem} [section]
\newtheorem*{theorem*}{Theorem}

\newtheorem*{proposition*}{Proposition}
\newtheorem{lemma}[theorem]{Lemma}
\newtheorem*{lemma*}{Lemma}
\newtheorem{corollary}[theorem]{Corollary}
\newtheorem*{corollary*}{Corollar}

\newtheorem*{fact*}{Fact}
\theoremstyle{definition}
\newtheorem{definition}[theorem]{Definition}
\newtheorem*{definition*}{Definition}
\newtheorem{claim}[theorem]{Claim}
\newtheorem*{claim*}{Claim}

\newtheorem*{conjecture*}{Conjecture}

\newtheorem{question}[theorem]{Question}

\newtheorem{example}[theorem]{Example}
\newtheorem*{example*}{Example}
\newtheorem*{AIstatement*}{AI statement}
\newtheorem*{leanformalization}{Lean formalization}
\newtheorem{remark}[theorem]{Remark}
\newtheorem*{remark*}{Remark}

\newtheorem*{note*}{Note}
\newtheorem*{question*}{Question}

\newcommand{\norm}[1]{\left\lVert #1 \right\rVert}

\DeclareMathOperator{\ran}{ran}

\DeclareMathOperator{\supp}{supp}

\DeclareMathOperator{\rank}{rank}

\newcounter{my_enumerate_counter}
\newcommand{\pushcounter}{\setcounter{my_enumerate_counter}{\value{enumi}}}
\newcommand{\popcounter}{\setcounter{enumi}{\value{my_enumerate_counter}}}

\usepackage{enumitem}

\title[Uniform Roe and quasi-local algebras]{Uniform Roe and quasi-local algebras beyond the metrizable setting}

\author[B.\ M.\ Braga]{Bruno M.\ Braga}

\address[Braga]{IMPA, Estrada Dona Castorina 110, 22460-320, Rio de Janeiro, Brazil}
\email{demendoncabraga@gmail.com}
\urladdr{https://sites.google.com/site/demendoncabraga/}
\thanks {B. M. Braga was partially supported by FAPERJ, grant E-26/204.317/2025, by CNPq, grant 303182/2026-1, and by Serrapilheira, grant R-2501-51476.}

\author[A. Buss]{Alcides Buss}
\address[Buss]{Universidade Federal de Santa Catarina, 88040-970 Florianopolis SC, Brazil}
 \email{alcides.buss@ufsc.br}
 \urladdr{http://www.mtm.ufsc.br/~alcides}
 \thanks{A. Buss was partially supported by CNPq and FAPESC}

\author[L. F. Garcia]{ Luiz Felipe Garcia}
\address[Garcia]{Universidade Federal de Santa Catarina, 88040-970 Florianopolis SC, Brazil}
 \email{lfgarcia98@gmail.com}

\author[T. Pacheco]{Tomás Pacheco}
\address[Pacheco]{Universidade Federal de Santa Catarina, 88040-970 Florianopolis SC, Brazil}
 \email{tomas.pacheco@tecnico.ulisboa.pt}

\author[A. Vignati]{Alessandro Vignati}
\address[Vignati]{Institut de Math\'ematiques de Jussieu - Paris Rive Gauche (IMJ-PRG)\\
 Universit\'e Paris Cit\'e\\ Institut Universitaire de France\\
 B\^atiment Sophie Germain\\
 8 Place Aur\'elie Nemours \\ 75013 Paris, France}
\email{ale.vignati@gmail.com}
\urladdr{http://www.automorph.net/avignati}
\thanks{A. Vignati is supported by an IUF grant and the ANR JCJC grant ROAR 25-CE40-5029.}

\date{\today}

\begin{document}

\begin{abstract}
We show that the product of matrix algebras $\prod_n\mathrm M_n(\C)$ embeds into the uniform Roe algebra of $\N$ endowed with the maximal uniformly locally finite coarse structure. On the other hand, if $\prod_n\mathrm M_n(\C)$ embeds into the uniform Roe algebra of a uniformly locally finite coarse space $(X,\cE)$, then $\cE$ cannot be generated by fewer than $2^{\aleph_0}$ entourages. We also show that, if $(X,\cE)$ contains an injective coarse image of an asymptotic expander, then there is a projection in the quasi-local algebra of $(X,\cE)$ which does not belong to the uniform Roe algebra of $X$ endowed with the maximal uniformly locally finite coarse structure. Some of our results are alternative proofs to theorems recently obtained by Nishikawa. In particular, while Nishikawa uses probabilistic arguments to show that there are elements in the quasi-local algebra of the maximal uniformly locally finite coarse structure of $\N$ which are not in its uniform Roe algebra, we present a concrete construction of such elements.
\end{abstract}
\maketitle

\section{Introduction}\label{Introduction}

Coarse geometry studies spaces as they appear from far away: local features are disregarded and only the large-scale structure is kept. As is common in the subject, the metric spaces considered here are discrete and \emph{uniformly locally finite} (\emph{u.l.f}.\ from now on), meaning that for every $r>0$ there is a uniform bound on the cardinalities of the balls of radius $r$. Motivating examples are the Cayley graphs of finitely generated groups   and discretizations of Riemannian manifolds; we refer to the monographs \cite{NowakYuBook,RoeBook} for further background on coarse geometry. 

Metric spaces are not the only setting in which large-scale considerations make sense. Roe’s coarse
structures (see \cite[Chapter 2]{RoeBook})  axiomatize the family of \emph{uniformly bounded} relations
of a metric space.\footnote{Similar abstractions of metric spaces which serve the same purpose are called \emph{balleans}, see \cite{Protasov.Metrizable,ProtasovZarichnyi.Asympt}.} Precisely, a \emph{coarse structure} on a set $X$ is a family $\mathcal E$ of subsets of $X\times X$,  called
\emph{entourages}, which contains the diagonal and is closed under subsets, finite unions, inverses and
compositions --- we refer to \S\ref{Section.Prel} for more details. To view a metric space as a coarse space, one only needs to notice that a metric on $X$ generates a coarse structure by taking  all subsets of $X\times X$ on which the metric is bounded. A coarse structure coming from a metric by this process is called \emph{metrizable} and this happens   exactly when the coarse structure  is countably generated --- here we allow the metric to take infinite values.  In this setting, uniform local finiteness amounts to asking that each entourage has uniformly bounded rows and columns, meaning that, for each $E\in\mathcal E$, the quantity
\[
\mathrm{width}(E)=\sup_{x\in X}\max \{|\{y\in X\mid (y,x)\in E\}|,|\{y\in X\mid (x,y)\in E\}|\}
\]
is finite. Important for us will be the \emph{maximal u.l.f.\ coarse structure} on a set $X$, denoted by $\mathcal E_{\max}$, consisting of all subsets of $X\times X$ of finite width.

Trying to generalize the Atiyah–Singer
index theorem outside the compact realm, in the late 80s,  Roe defined a family of \cstar-algebras aiming to encode in operator algebraic terms the large-scale geometry of metric spaces;  \cstar-algebras of this type are now referred to as  \emph{Roe-like algebras}. They are  incredible tools for applications  across several areas of mathematics, in particular in  index theory (\cite{Spakula:2009tg}), \cstar-algebra theory (\cite{Rordam:2010kx}), single operator theory (\cite{SpakulaWillett2017}), topological dynamics (\cite{Kellerhals:2013aa}), and mathematical physics (\cite{Kubota2017}).

Chief among Roe-like algebras is the uniform Roe algebra: let $(X,d)$ be a u.l.f.\ metric space,   $\ell_2(X)$  be the Hilbert space of complex-valued square-summable functions on $X$, and $(\delta_x)_{x\in X}$ be its    canonical orthonormal basis. The \emph{propagation} of an operator  $a\in\mathcal B(\ell_2(X))$  is the quantity
\[
\propg(a)=\sup\{d(x,x') \mid \langle a\delta_x,\delta_{x'}\rangle\neq 0\}.
\]
The \emph{uniform Roe algebra} of $X$, denoted $\cstu(X,d)$, is the norm closure in $\cB(\ell_2(X))$ of the $^*$-algebra of finite propagation operators. A close relative of the uniform Roe algebra crucial for our purposes is given by quasi-local operators. For $A\subseteq X$, we let $\chi_A\in\ell_\infty(X)$ be the orthogonal projection of $\ell_2(X)$ onto $\ell_2(A)$. Viewed as an operator on $\ell_2(X)$ of propagation zero, each $\chi_A$ belongs to the uniform Roe algebra of $X$.  An operator $a\in\mathcal B(\ell_2(X))$ is \emph{quasi-local} if for every $\varepsilon>0$ there is $R>0$ such that $\|\chi_Aa\chi_B\|<\varepsilon$ whenever $d(A,B)\geq R$. Quasi-local operators form a \cstar-algebra called the \emph{quasi-local algebra} of $X$, denoted by $\cstql(X,d)$. Since finite propagation operators are quasi-local, we immediately have
\[
\cstu(X,d)\subseteq\cstql(X,d).
\]
Uniform Roe and quasi-local algebras can be readily generalized to the general coarse setting, where finite propagation is replaced by the support of a given operator (viewed as an $X$-by-$X$ matrix) being an entourage, and quasi-locality is generalized accordingly by quantifying over entourages --- this is defined carefully in Section~\ref{Section.Prel}. In case of coarse spaces, we write $\cstu(X,\cE)$ and $\cstql(X,\cE)$ instead of $\cstu(X,d)$ and $\cstql(X,d)$, respectively. We emphasize that $\cstu(X,\cE)$ and $\cstql(X,\cE)$  are more general and this notation does not mean to imply the coarse structure is not metrizable.

Our research is motivated by the   study of the inclusion $\cstu(X,\cE)\subseteq\cstql(X,\cE)$. Roe himself asked whether the inclusion $\cstu(X,\cE)\subseteq\cstql(X,\cE)$ could be proper (\cite[page 20]{Roe:1996dn}). If $\cstu(X,\cE)$ and $\cstql(X,\cE)$ coincide, one has a method for checking whether an operator belongs to a uniform Roe algebra merely by estimating norms of off-diagonal block restrictions of the operator, without having to explicitly produce finite propagation approximants. This is crucial, for instance, in the work of Engel (see \cite{Engel:2014tx,Engel:2018vm}) on the index theory of pseudo-differential operators. In general, quasi-locality is typically much easier to verify than membership in $\cstu(X,\cE)$, and often preferred for practical purposes (e.g., \cite{Spakula:2017aa}).

The first relevant result regarding this inclusion appeared in \cite{Spakula:2017aa} and it was soon strengthened by \cite[Theorem 3.3]{SpakulaZhang2020}, where \v{S}pakula and Zhang showed that if the metric space $(X,d)$ has   property A\footnote{Property A is an amenability-like
property of metric spaces, equivalent to many regularity properties, notably exactness (in the case of finitely generated groups, see \cite{DelaRenault}), and nuclearity (and even exactness) of the uniform Roe algebra (\cite{Sako2020}).} of Yu (\cite[Definition 2.1]{Yu2000}), then $\cstu(X,d)$ equals $\cstql(X,d)$. Later, the study of whether $\cstu(X,d)$ might equal $\cstql(X,d)$ was linked with the existence of certain Cartan subalgebras inside $\cstql(X,d)$ (\cite{LiNowakSpakulaZhang2021GGD}), a study which continued in \cite{SquareEmb}, where, trying to understand which von Neumann algebras might embed into Roe-like algebras, the authors asked whether it is possible that the algebra $\prod_n\mathrm{M}_n(\C)$ could embed inside a uniform Roe algebra. 

Answering this question led to a major breakthrough: working in the metric setting,  Ozawa showed that if $(X,d)$ is a u.l.f.\ metric space containing  an expander graph\footnote{Expander graphs are sequences of larger and larger sparse yet uniformly regular graphs. In this area of research they were used to construct counterexamples to the Baum--Connes conjecture (\cite{SkandalisTuYu2002}). For more information, see \cite{LubotzkyBook2010}.}, then $\prod_{n\in\N}\mathrm{M}_n(\C)$ embeds into $\cstql(X,d)$  (\cite[Theorem B]{Ozawa2023JEMS}), while $\prod_{n\in\N}\mathrm{M}_n(\C)$ can never embed inside the uniform Roe algebra of a u.l.f.\ metric space  (\cite[Theorem  A]{Ozawa2023JEMS}). This provided the first examples where $\cstu(X,d)$ and $\cstql(X,d)$ are different. Our paper  follows up on Ozawa's work and its main goal is to understand the distinction between  uniform Roe and quasi-local algebras outside the metric scenario. In particular, we obtain alternative proofs for \cite[Theorems A  and B]{Ozawa2023JEMS}. Precisely, we answer the following questions in this paper:

\begin{question}\label{ques:main}
  Can $\prod_n\mathrm{M}_n(\C)$ embed into the uniform Roe algebra of a u.l.f.\ coarse space?
\end{question}

\begin{question}\label{ques:main.2}
 Given a set $X$, are there operators in $\cB(\ell_2(X))$  which are quasi-local with respect to some u.l.f.\ metric on $X$ but   cannot belong to the uniform Roe algebra of any  u.l.f.\ coarse structure on $X$? In particular, is the inclusion $\cstu(\N,\mathcal E_{\max})\subseteq\cstql(\N,\mathcal E_{\max})$ proper?
\end{question}

\begin{remark}
While we were in the process of writing the  solutions to the problems above,   Nishikawa posted them in  \cite{Nishikawa2026Arxiv}. The proofs we obtained  are however  considerably different and, we believe, should be of interest to the community. Besides that, we also opted for a different approach to exposition, which we believe is now one of the most important aspects of an article. The results are presented with a fair amount of detail and are aimed at a broader readership. We also point out that Fu, Li, and Zhang have recently posted a preprint showing that if $(X,d)$ is a u.l.f.\ metric space, then   $\cstu(X,d)=\cstql(X,d)$ if and only if $X$ has property A (\cite[Theorem A]{FuLiZhang2026arxiv}).
\end{remark}

We now describe our findings. Our  first main result, proved in \S\ref{S.products},  answers Question~\ref{ques:main}. Given a set  $X$ and a disjoint sequence of  finite subsets  $(X_n)_n$ of $X$, let  $\mathcal E_{\max,(X_n)_n}$  be the coarse structure on $X$ consisting of the  subsets of $X\times X$ of finite width whose off-diagonal parts are contained in    $\bigsqcup_nX_n\times X_n$. This should be seen as  the `disconnected' version of the maximal u.l.f.\ coarse structure $\mathcal E_{\max}$ with respect to $(X_n)_n$.\footnote{Recall, given a coarse space $(X,\cE)$, a subset $A\subseteq X$ which is maximal with respect to inclusion for the property that   $\{(x,y)\}\in \cE$ for all $x,y\in A$ is a \emph{coarse connected component} of $X$. We say that $X$ is \emph{connected} if it is a coarse connected component of itself.}

\begin{theorem}\label{thm:main}
Let $X$ be an infinite set with a partition into finite sets $X=\bigsqcup_nX_n$ such that $\lim_n|X_n|=\infty$. Then $\prod_n \mathrm M_n(\C)$ embeds into $\cstu(X,\cE_{\max,(X_n)_n})$.
\end{theorem}

After passing to subsets of a subsequence of the blocks and relabelling them as $X_n$, the proof of Theorem \ref{thm:main} is based on finding a sequence of rank $n$ projections $p_n\in\mathcal B(\ell_2(X_n))$ such that
\begin{equation}\label{eq.Intro1}
p=\SOTh\sum_np_n\in\cstu(X,\mathcal E_{\max,(X_n)_n}).    
\end{equation}
In addition, the projections $p_n$ are chosen so that if $\varepsilon>0$ is fixed, then for all sufficiently large $n\in\N$ and a unitary $u\in p_n\mathcal B(\ell_2(X_n))p_n$ there is a permutation unitary $v\in \mathcal B(\ell_2(X_n))$ such that 
\begin{equation}\label{eq.Intro2}
    \norm{vp_n-u}<\varepsilon.
\end{equation}
Since $\cstu(X,\mathcal E_{\max,(X_n)_n})$ contains all operators of the form $\SOTh\sum_n v_n$ where each $v_n$ is a permutation unitary in $\mathcal B(\ell_2(X_n))$, Equations~\eqref{eq.Intro1} and~\eqref{eq.Intro2} give that every unitary in $\prod_np_n\mathcal B(\ell_2(X_n))p_n$ belongs to $\cstu(X,\mathcal E_{\max,(X_n)_n})$. Since each $p_n$ has rank $n$, we get an embedding
\[
\prod_n\mathrm{M}_n(\C)\cong \prod_np_n\mathcal B(\ell_2(X_n))p_n\subseteq\cstu(X,\mathcal E_{\max,(X_n)_n}).
\]
The main technical content in our proof goes into proving Equations~\eqref{eq.Intro1} and~\eqref{eq.Intro2}. For Equation~\eqref{eq.Intro1}, we use standard Fourier analysis (see Lemma~\ref{lem:projections}), while Equation~\eqref{eq.Intro2} is probabilistic in nature and relies on the Central Limit Theorem (see Lemma~\ref{lem:matching}).

 Still related to Question~\ref{ques:main}, we prove the following.

\begin{theorem}\label{thm:how.many.entourages.needed}
Let $(X,\mathcal E)$ be a   u.l.f.\ coarse space and suppose that $\prod_n\mathrm M_n(\C)$ embeds in $\cstu(X,\mathcal E)$. Then $\cE$ cannot be generated by fewer than  $2^{\aleph_0}$ elements.
\end{theorem}

As already mentioned, \cite[Theorem A]{Ozawa2023JEMS} shows that $\prod_n\mathrm M_n(\C)$ cannot embed into the uniform Roe algebra of a u.l.f.\ metric space. As metrizability of a coarse structure is equivalent to it being countably generated, Theorem~\ref{thm:how.many.entourages.needed} is a strengthening of \cite[Theorem A]{Ozawa2023JEMS}, and its proof follows a completely different route. Notice that, if   the Continuum Hypothesis\footnote{$\mathrm{CH}$ is the statement that there is no cardinal strictly  between $|\mathbb N|$ and $|\mathbb R|$, or, in symbols, that $2^{\aleph_0}=\aleph_1$.} $\mathrm{CH}$ is assumed, Theorem \ref{thm:how.many.entourages.needed} would already be established by Ozawa's result.

We now move to Question~\ref{ques:main.2}, treated in \S\ref{S.urvsql}. In this direction, we prove the following:

\begin{theorem}\label{Thmi.Asymp.Exp.URANotQLA}
If $(X,\cE)$ is a u.l.f.\ coarse space which contains an injective coarse image of an asymptotic expander, then there is a projection in $\cstql(X,\cE)$ which is not in  $ \cstu(X,\cE_{\max})$.
\end{theorem}

In order to keep this introduction concise, we postpone the definition of asymptotic expanders to Definition \ref{Definition.Asyp.Exp} below. For now, we simply say that these are u.l.f.\ metric spaces which weaken the  concept of expander graphs.

In a nutshell, the proof of Theorem \ref{Thmi.Asymp.Exp.URANotQLA} splits into two main parts.  Given a set $X$ with a partition $X=\bigsqcup_{n}X_n$ into finite subsets $(X_n)_n$, we let 
\[
\mathrm{Id}_{2,4}\colon \ell_2(X)\to \ell_4(X)
\]
be the formal identity. Clearly, $\|\mathrm{Id}_{2,4}\|=1$. The first step of the proof consists of showing that if $(V_n)_n$ is a sequence such that each $V_n$ is a subspace of $\ell_2(X_n)$ and $(\|\mathrm{Id}_{2,4}\restriction V_n\|)_n$ approaches zero fast enough with respect to $|X_n|$, then 
\[
p=\SOTh\sum_np_n\in \cstql(X,\cE),
\]
provided that $X=\bigsqcup_nX_n$ is an asymptotic expander and that each $p_n$ is the orthogonal projection of $\ell_2(X)$ onto $V_n$ (see  Theorem \ref{Thm.Projections.in.qla.with.asym.exp}). Secondly, we use Fourier analysis to find appropriate sequences $(X_n)_n$ of finite sets and subspaces $V_n\subseteq \ell_2(X_n)$ satisfying the hypotheses of the first
step.  Sidon sets (see Definition \ref{Definition.Sidon}) together with  the work of  Mockenhaupt and Tao in \cite{MockenhauptTao2004Duke} will be important to estimate the norms of  $(\|\mathrm{Id}_{2,4}\restriction V_n\|)_n$. Moreover we establish further properties of each $V_n$ and, consequently, of each $p_n$, in order to guarantee that $p$ cannot be approximated by operators whose support has uniformly bounded rows and columns. This is done in Theorem \ref{Thm.p.notin.uRa.max}.
 
We highlight   an immediate corollary of Theorem \ref{Thmi.Asymp.Exp.URANotQLA}.

\begin{corollary}\label{thmi:uraqlmaxdiffer}
The inclusion $\cstu(\N,\mathcal E_{\max})\subseteq \cstql(\N,\cE_{\max})$ is proper.\qed
\end{corollary}

It is interesting to point out that, while Corollary~\ref{thmi:uraqlmaxdiffer} was   obtained in \cite[Theorem B]{Nishikawa2026Arxiv}, Nishikawa's proof is  probabilistic. Our proof of Theorem~\ref{Thmi.Asymp.Exp.URANotQLA} and, consequently, of Corollary~\ref{thmi:uraqlmaxdiffer}, on the other hand, is deterministic:    we construct   a specific  projection and show this projection is in  $\cstql(\N,\mathcal E_{\max})$ but not in   $ \cstu(\N,\cE_{\max})$.

%\begin{theorem}\label{thmi:how.many.entourages.needed}
%Let $(X,\cE)$ be a u.l.f.\ coarse space and suppose that $\prod_n\mathrm M_n(\C)$ embeds into $\cstu(X,\cE)$. Then \marginpar{Ale: I am unsure this belongs to the introduction.}any generating set for the coarse structure $\cE$ has cardinality at least continuum.
%\end{theorem}

\begin{AIstatement*}
For Theorem~\ref{thm:main}, while the main strategy is due to the authors, the concrete construction of the projections $p_n$ (Lemma~\ref{lem:projections}) and the idea of `convergence to the Gaussian' in Lemma~\ref{lem:matching} were obtained with the aid of artificial intelligence (explicitly ChatGPT Astra 6 and Sol 5.6). The main idea of the proof of Theorem~\ref{thm:how.many.entourages.needed}, which    constructs  a tree of unitaries   such that every entourage can only approximate finitely many of them is the authors, but ChatGPT was used to help develop the idea further. Likewise, artificial intelligence is behind the construction of the parabolic projections used in Theorem \ref{Thm.Main.uRaVSqla}, from which  Theorem~\ref{Thmi.Asymp.Exp.URANotQLA} is deduced. ChatGPT has also been used for proofreading and for the Lean verification of the articles results (see the Lean verification paragraph below for more on that). All arguments suggested by LLMs were heavily modified by the authors for clarity.
\end{AIstatement*}

 \begin{leanformalization}
Formalizations of the main results of this paper, together with
their supporting proofs, were produced using GPT-6.2 Astra and
verified in Lean 4 (version 4.33.1), using Mathlib (version 4.33.1)
and additional source files included in the repository.
The source files and verification instructions are publicly
available at
\begin{center}
\url{https://github.com/demendoncabraga/uRa_qla_nonmetrizable}.
\end{center}
\end{leanformalization}

\section{Preliminaries}\label{Section.Prel}

  \subsection{Coarse spaces}  Let $X$ be a set. A family $\cE$ of subsets of $X\times X$ is a \emph{coarse structure on $X$} if 
    \begin{enumerate}
        \item $\Delta_X=\{(x,x)\in X^2\mid x\in X\}\in \cE$,
        \item $E\in \cE$ and $F\subseteq E$ imply $F\in \cE$, 
        \item $E,F\in \cE$ implies $E\cup F\in \cE$,
        \item $E\in \cE$ implies $E^{-1}=\{(y,x)\in X^2\mid (x,y)\in E\}\in \cE$, and
        \item $E,F\in \cE$ implies $E\circ F=\{(x,y)\in X^2\mid \exists z\in X,\ (x,z)\in E\wedge (z,y)\in F\}\in \cE$.
    \end{enumerate}
    The pair $(X,\cE)$ is called a \emph{coarse space}. In the category of coarse spaces, the morphisms are the coarse maps. Precisely, a map $f\colon (X,\cE)\to (Y,\cF)$ between coarse spaces is called \emph{coarse} if \[(f\times f)[\cE]\subseteq \cF.\]

Coarse spaces generalize the notion of uniform boundedness outside the realm of metric spaces. If $(X,d)$ is a metric space, then its canonical coarse structure is given by
\[\cE_d=\left\{E\subseteq X\times X\mid \sup_{(x,y)\in E}d(x,y)<\infty\right\}.\]

Given a coarse space $(X,\cE)$, we view an operator $a \in \cB(\ell_2(X))$ as an $X$-by-$X$ matrix and define its support as 
\[\supp(a)=\{(x,y)\in X\times X\mid \langle a\delta_y,\delta_x\rangle\neq 0\}.\]
We say that $a$ is \emph{controlled} if $\supp(a)\in \cE$; this is the coarse version of having finite propagation. The uniform Roe algebra of $(X,\cE)$, denoted by $\cstu(X,\cE)$, is the norm closure of all operators in $\cB(\ell_2(X))$ with controlled supports. On the other hand, the quasi-local algebra of $(X,\cE)$, denoted by $\cstql(X,\cE)$, is the set of all operators $a\in \cB(\ell_2(X))$ such that, for all $\eps>0$ there is $E\in \cE$ such that, for all $A,B\subseteq X$, $(A\times B)\cap E=\emptyset$ implies $\|\chi_A a\chi_B\|\leq \eps$.

\subsection{SOT-sums of averaging projections in uniform Roe algebras}

In order to show that uniform Roe algebras of nonmetrizable spaces may contain the product of matrix algebras, SOT-sums of averaging projections with respect to arbitrary disjoint sequences of finite subsets will be essential. We now recall some basic terminology and important results about these projections. 

\begin{definition}
Let $X$ be a set and $F\subseteq X$ be finite. The \emph{averaging projection over $F$} is the projection $p\in \cB(\ell_2(F))$ onto the elements of $\ell_2(F)$ with constant coefficients, i.e., $p$ averages over all coordinates indexed by $F$ and its matrix entries are 
\[
\langle p\delta_y,\delta_x\rangle =\frac{1}{|F|}\ \text{ for all }\ x,y\in F.
\]
Under the usual identification of $\cB(\ell_2(F))$ as a subalgebra of $\cB(\ell_2(X))$, we view $p$ as an element in $\cB(\ell_2(X))$.
\end{definition} 

Although this may seem counterintuitive, Higson, Lafforgue, and Skandalis showed that certain u.l.f.\ metric spaces $X$ may have uniform Roe algebras containing projections of the form 
\[
\SOTh\sum_np_n
\]
where each $p_n$ is an averaging projection over a subset $X_n$ of $X$ with $|X_n|\to\infty$ as $n\to \infty$. Indeed, they showed that this is always the case if $X=\bigsqcup_nX_n$ is a sequence of  expander graphs (see \cite[pages 348–349]{higson2002counterexamples}). As the maximal u.l.f.\ coarse structure $\cE_{\max}$ on an infinite set $X$ contains coarse structures of expander graphs, $\cstu(X,\cE_{\max})$ also contains such projections. 

Notice that the argument above  does not immediately allow us to conclude that $\cstu(X,\cE_{\max})$ contains SOT-sums of averaging projections over arbitrary disjoint sequences of finite subsets of $X$. This is because the argument needs the disjoint finite subsets to admit an expander structure and this imposes restrictions on the cardinalities of the $(X_n)_n$. However, there are expander graphs whose vertex sets have cardinality $2n$ (see \cite[Proposition 1.2.1]{Lubotzky1994BookExpanders}). This straightforwardly implies that $\cstu(X,\cE_{\max})$ contains SOT-sums of averaging projections on arbitrary disjoint sequences of finite subsets of $X$ (this is done in detail in \cite[Proposition 2.3]{Manuilov.uRamax}).

At last, before finishing our discussion on SOT-sums of averaging projections, we notice that the coarse structure $\cE_{\max}$ is a bit of an overkill for what we will need. Indeed,   given a disjoint sequence $(X_n)_n$ of   finite subsets of $X$, as long as the averaging projections live inside the sets $(X_n)_n$, the coarse structure $\cE_{\max,(X_n)_n}$ defined in \S\ref{Introduction} is more than enough for us. We formalize this with a definition and a lemma.

\begin{definition}
Let $X$ be a set and $(X_n)_n$ be a disjoint sequence of finite subsets of $X$. A disjoint sequence of finite subsets $(F_j)_j$ of $X$ is \emph{compatible with $(X_n)_n$} if for all $j\in\N$ there is $n\in\N$ such that $F_j\subseteq X_n$.
\end{definition}

The next lemma sums up our discussion above. 

\begin{lemma} \label{lem:averaging}
Let $X$ be a set and $(X_n)_n$ and $(F_n)_n$ be disjoint sequences of finite subsets of $X$. Assume that $(F_n)_n$ is compatible with $(X_n)_n$. For each $n\in\N$, let $p_n$ denote the averaging projection over $F_n$. Then,
\begin{flalign*}
 && \SOTh\sum_{n}p_n\in \cstu(X,\mathcal E_{\max,(X_n)_n}). && \qed
\end{flalign*}
\end{lemma}

\section{Products of matrix algebras inside uniform Roe algebras}\label{S.products}

 The goal of this section is to show that uniform Roe algebras of u.l.f.\ coarse spaces may contain the product of matrix algebras $\prod_n\mathrm M_n(\C)$ (Theorem \ref{thm:main}). This is opposed to the metric scenario in which Ozawa showed that this can never happen (\cite[Theorem A]{Ozawa2023JEMS}). Strengthening Ozawa's result, we finish this section showing that   if $\prod_n\mathrm M_n(\C)$ embeds into $\cstu(X,\cE)$, then $\cE$ cannot be generated by fewer than ${2^{\aleph_0}}$ subsets (Theorem \ref{thm:how.many.entourages.needed}). \\

We shall now start the construction of   a specific set $X=\bigsqcup_nX_n$ and projections $(p_n)_n$, with  each $p_n$ in $\cB(\ell_2(X_n))$, such that   \[
\prod_n\mathrm{M}_n(\C)\cong \prod_np_n\cB(\ell_2(X_n))p_n\subseteq \cstu(X,\cE_{\max,(X_n)_n}).
\]
Our construction, as well as the proof of Lemma \ref{lem:projections}, makes use of standard Fourier analysis. For the convenience of the non-expert, we opted for providing a fair amount of detail as well as references below. For a detailed treatment of the subject, we refer to \cite[Chapter 7]{SteinShakarchi.Fourier} or \cite[Chapter 8]{ODonnell2014Book}. We apologize to the experts in Fourier analysis in case of any pedantry.

Let us start our construction. Consider the abelian group of the $4$th roots of unity, say 
\[
\Omega=\{1,i,-1,-i\},
\]
and for each $n,m\in\N$, define 
\begin{equation}\label{Eq.def.DnmXnm}
D_{n,m}=\{1,\ldots,n\}\times\{1,\ldots,m\}\ \text{ and }\  X_{n,m}=\Omega^{D_{n,m}}.
\end{equation}
Endowed with entrywise multiplication,   $X_{n,m}$ is an abelian group of size $4^{nm}$ and each element in it can be seen as an $n$-by-$m$ matrix with entries in $\Omega$. We write $x\in X_{n,m}$ as $x=[x_{j,k}]$ where each $x_{j,k}\in \Omega$ and $(j,k)$ is understood to be in ${D_{n,m}}$. 
 
Fix $n,m\in\N$ and let us construct a rank $n$ projection in $\mathcal B(\ell_2(X_{n,m}))$. For each $(j,k)\in {D_{n,m}}$, let $e_{j,k}\in \ell_2(X_{n,m})$ be the vector given by 
\[
e_{j,k}(x)=\frac{1}{2^{nm}}x_{j,k}\ \text{ for all }\ x\in X_{n,m}.
\]
Each $e_{j,k}$ is a normalized character of the abelian group $X_{n,m}$ (see \cite[Definition 8.57]{ODonnell2014Book}) and, consequently, $(e_{j,k})_{(j,k)\in D_{n,m}}$ are orthonormal (see \cite[Proposition 8.13]{ODonnell2014Book}). For each $j\in \{1,\ldots, n\}$, let 
 \begin{equation}\label{Eq.formula.z_j}
 z_j=\frac{1}{\sqrt{ m}}\sum_{k=1}^m e_{j,k}.
\end{equation}
An easy computation shows that $(z_j)_{j=1}^n$ are orthonormal. For $n,m\in\N$, let $p_{n,m}$ be the orthogonal projection of $\ell_2(X_{n,m})$ onto the span of $\{z_1,\ldots, z_n\}$, so that $\rank(p_{n,m})=n$.

An easy observation:

\begin{lemma}\label{lem:projectionsghosts}
Let $(m_n)_n$ be a sequence of naturals. Then, for $(X_{n,m_n})_n$ and $(p_{n,m_n})_n$ as defined above, we have that $\SOTh\sum_n p_{n,m_n}$ is a ghost.
\end{lemma}
\begin{proof}
For every $n\in \N$ and $x,y\in X_{n,m_n}$, we have that 
\[
\langle p_{n,m_n}\delta_x,\delta_y\rangle=\sum_{j=1}^n\overline{z_j(x)} z_j(y).
\]
Since $|z_j(x)|\leq \sqrt{m_n}2^{-nm_n}$, 
\[
\sup_{x,y\in X_{n,m_n}}|\langle p_{n,m_n}\delta_x,\delta_y\rangle|\leq nm_n4^{-nm_n}.
\]
This shows that $\SOTh\sum_n p_{n,m_n}$ is a ghost.
\end{proof}

\begin{lemma}\label{lem:projections}
Let $(m_n)_n$ be a sequence of even natural numbers. Then, for $(X_{n,m_n})_n$ and $(p_{n,m_n})_n$ as defined above, we have that $\SOTh\sum_n p_{n,m_n}$ is a ghost projection in $ \cstu\left(\bigsqcup_n X_{n,m_n},\mathcal E_{\max,(X_{n,m_n})_n}\right)$.
\end{lemma}

\begin{proof}
In order to simplify notation, for each $n\in\N$, let 
\[D_n=D_{n,m_n},\ X_n=X_{n,m_n},\ p_n=p_{n,m_n}, \text{ and }\ p=\SOTh\sum_np_n.\]
Let also 
\[
X=\bigsqcup_nX_n \ \text{ and }\ \mathcal E=\mathcal E_{\max,(X_n)_n}.
\]
Before delving into details, let us briefly mention the strategy of the proof. By Lemma \ref{lem:averaging}, SOT-sums of averaging projections with respect to disjoint sequences of finite subsets of $X$ compatible with $(X_n)_n$ must always be in $\cstu(X,\cE)$. We will produce an operator $c=\SOTh\sum_nc_n$, where each $c_n$ is in $\cB(\ell_2(X_n))$, and such that $\|c^k-p\|\to 0$ as $k\to \infty$. Moreover, $c$ will be defined as the product of SOT-sums of averaging projections as above and an operator whose rows and columns have at most 4 nonzero entries. By Lemma \ref{lem:averaging}, this ensures that $c$ is in $\cstu(X,\cE)$ and, consequently, that $p$ is also in $\cstu(X,\cE)$ as desired.

We work on each $X_n$ independently, so fix $n\in\N$ and write $m=m_n$ for now. We start by constructing two kinds of averaging projections; for that, we should define the subsets of $X_n$ which we want to average over. First, let $S_{\mathrm{row}}({D_{n}})$ denote the group of all permutations of $D_n$ which  preserve each row. More precisely, if $\sigma\in S_{\mathrm{row}}({D_{n}})$ then there are permutations $\sigma_1,\ldots, \sigma_n$ of $\{1,\ldots,m\}$ such that $\sigma(j,k)=(j,\sigma_j(k))$ for all $(j,k)\in {D_{n}}$. Abusing notation, we let $\sigma$ act on $X_n$ by letting 
\[
\sigma([x_{j,k}])=[x_{\sigma(j,k)}]
\]
for all $[x_{j,k}]\in X_n$. The orbits of this action partition $X_n$. Define $b_n$ to be the sum of the averaging projections over each of the elements in this partition of $X_n$. Explicitly, 
\[
(b_n\xi)_x=\frac{1}{|S_{\mathrm{row}}({D_{n}})|}\sum_{\sigma\in S_{\mathrm{row}}({D_{n}})}\xi_{\sigma(x)}
\]
for all $\xi=(\xi_y)_{y\in X_n}\in \ell_2(X_n)$ and all $x\in X_n$.

For each $A\subseteq D_n$, consider the partition of $X_n$ into elements which coincide on $A$; i.e., $x,y\in X_n$ are in the same piece of this partition if $x_{\restriction A}=y_{\restriction A}$. Each of the subsets in this partition has cardinality $4^{|D_n\setminus A|}$. Let $a_{n,A}$ be the sum of the averaging projections over each of the pieces in this partition; explicitly
\begin{equation}\label{Eq.Formula.aA}
(a_{n,A}\xi)_x=\frac{1}{4^{|D_n\setminus A|}}\sum_{\substack{ y\in X_n\\ y_{\restriction A}=x_{\restriction A}}} \xi_y
\end{equation}
for all $\xi=(\xi_y)_{y\in X_n}\in \ell_2(X_n)$ and all $x\in X_n$. Alternatively, $a_{n,A}$ is the coordinate projection with respect to a product Fourier basis. Since this product Fourier basis will be used in Claim \ref{Claimcestimate} below, we take this moment to recall it. For each $\alpha=(\alpha_{j,k})_{(j,k)\in {D_n}}\in\{0,1,2,3\}^{D_n}$, let $\chi_\alpha\in \ell_2(X_n)$ be given by 
\[
\chi_\alpha(x)=\frac{1}{2^{nm}}\prod_{(j,k)\in {D_n}}x_{j,k}^{\alpha_{j,k}}\ \text{ for all }\ x\in X_n.
\]
So, $(\chi_\alpha)_\alpha$ are the normalized characters of the abelian group $X_n$ and form an orthonormal basis for $\ell_2(X_n)$ (see \cite[Proposition 8.13]{ODonnell2014Book}). Notice that, if $\alpha$ is such that $\alpha_{j,k}=1$ and $(j,k)$ is the only one of $\alpha$'s coordinates which is nonzero, then $\chi_{\alpha}=e_{j,k}$. Moreover, letting 
\[
S_\alpha=\{(j,k)\in D_n\mid \alpha_{j,k}\neq 0\},
\] 
we have 
\begin{equation}\label{Eq.anAchi.formula}
a_{n,A}\chi_\alpha=\left\{\begin{array}{cc}
\chi_\alpha,& \ \text{ if }\ S_\alpha\subseteq A,\\0,&\text{otherwise},
\end{array}\right.
\end{equation}
(see \cite[Proposition 8.19]{ODonnell2014Book}).
 
We now need a different projection which, unlike $b_n$ and the $a_{n,A}$'s, is not an averaging projection. However, as will be clear from its definition, each of the rows and columns of this projection will have at most 4 nonzero entries. Precisely, let $q_n$ be the orthogonal projection of $\ell_2(X_n)$ onto the span of the vectors $(\xi_x)_{x\in X_n}$ in $\ell_2(X_n)$ satisfying $\xi_{ix}=i\xi_x$ for all $x\in X_n$. Explicitly,
\[
(q_n\xi)_x=\frac{1}{4}\sum_{k=0}^3i^{-k}\xi_{i^kx}
\]
for all $\xi=(\xi_x)_{x\in X_n}\in \ell_2(X_n)$ and all $x\in X_n$.
Therefore, 
\[
\supp(q_n)=\{( i^kx,x)\mid x\in X_n,\ k\in \{0,1,2,3\}\}.
\]
As $q_n$ is self-adjoint, rows and columns of $q_n$ have exactly $4$ nonzero entries. 

It is immediate from their definitions that both $b_n$ and $q_n$ fix each $z_j$. Moreover, $q_n$ commutes with $b_n$ and with each of the $a_{n,A}$'s. This can be easily checked by the formulas above or, more conceptually, since the map $x\in X_n\mapsto ix\in X_n$ permutes the pieces of each of the two partitions of $X_n$ over which $b_n$ and $a_{n,A}$ average. 

Define 
\[
A_n=\{1,\ldots,n\}\times\{1,\ldots,m/2\} \ \text{ and } \ a_n=a_{n,A_n}
\]
and set
\begin{equation}\label{Eq.cn}
c_n=2q_nb_na_nb_nq_n.
\end{equation}
As $a_n$ is a projection,
%\begin{equation}\label{Eq.cn.2}
%c_n=2(a_nb_nq_n)^*(a_nb_nq_n)
%\end{equation}
%so, in particular, 
$c_n$ is positive. Also, since, for each $(j,k)\in D_n$, 
\[
b_n e_{j,k}=\frac{1}{m}\sum_{\ell=1}^me_{j,\ell}=\frac{1}{\sqrt{m}}z_j,
\]
it follows from \eqref{Eq.Formula.aA}, the definition of $a_n$, and \eqref{Eq.anAchi.formula} that 
\[
b_na_n z_j=b_n\left(\frac{1}{\sqrt {m }}\sum_{k=1}^{m/2}e_{j,k}\right)=\frac12z_j
\]
for all $j\in \{1,\ldots, n\}$. Therefore, as $p_n$ is the projection onto the span of $\{z_1,\ldots, z_n\}$, this shows that
\[
c_np_n=p_n, 
\]
thus $c_n$ acts as the identity on $\mathrm{ran}(p_n)$. As $c_n$ is self-adjoint, $c_n$ must also leave $\mathrm{ran}(p_n)^\perp$ invariant. Hence, in order to estimate $\|c_n^k-p_n\|$, it is enough to estimate the norm of $c_n$ restricted to $\mathrm{ran}(p_n)^\perp$. 

\begin{claim}\label{Claimcestimate}
We have $\|c_n(1 -p_n)\|\leq 1/2$.
\end{claim}

\begin{proof} 
Since $c_n=2q_nb_na_nb_nq_n$ is positive,
\[
\norm{c_n(1-p_n)}=\sup_{\xi\in \mathrm{ran}(p_n)^\perp, \norm{\xi}=1}\langle c_n\xi,\xi\rangle=\sup_{\xi\in\mathrm{ran}(p_n)^\perp, \norm{\xi}=1}2\|a_nb_nq_n\xi\|^2.
\]
Fix $\xi\in \mathrm{ran}(p_n)^\perp$ and let us estimate $\|a_nb_nq_n\xi\|$. For this, let 
\[
\eta=b_nq_n\xi.
\] 
As both $b_n$ and $q_n$ are orthogonal projections which leave the range of $p_n$ invariant, $\eta\in \mathrm{ran}(p_n)^\perp$. By the definition of $\eta$ and as $b_n$ and $q_n$ commute, it follows that 
\begin{equation}\label{Eq.bneta=etaqneta=eta}
b_n\eta=\eta\ \text{ and }\ q_n\eta=\eta.
\end{equation} 
Using that $(\chi_\alpha)_\alpha$ is an orthonormal basis of $\ell_2(X_n)$, write \begin{equation}\label{eq.eta.four}
\eta=\sum_{\alpha}\eta_\alpha\chi_\alpha.
\end{equation}
Let us show that $\eta_\alpha\neq 0$ implies $|S_\alpha|\geq 2$. Fix such $\alpha$. By the definition of $\chi_\alpha$, we have 
\begin{equation}\label{Eq.chi.i.fourier}
\chi_\alpha(ix)=i^{\sum_s\alpha_s}\chi_\alpha(x).
\end{equation}
As $\eta$ is in the range of $q_n$ by \eqref{Eq.bneta=etaqneta=eta}, we have 
\[
\eta_{ix}=i\eta_x\ \text{ for all }\ x\in X_n.
\]
Together with \eqref{Eq.chi.i.fourier}, this implies that 
\begin{equation}\label{Eq.mod.4}
\sum_s\alpha_s\equiv 1 \pmod 4.
\end{equation}
This immediately prevents $\alpha$ from being constantly zero, i.e., $|S_\alpha|>0$. Also, if $|S_\alpha|=1$, then \eqref{Eq.mod.4} implies that $\chi_\alpha=e_{j,k}$ for some $(j,k)\in S_\alpha$. As $\eta$ is in the range of $b_n$ (see \eqref{Eq.bneta=etaqneta=eta}), the coordinates of $\eta$ are invariant under permutations in $S_{\mathrm{row}}(D_n)$. Therefore, the coefficients of $\eta$ in \eqref{eq.eta.four} corresponding to $e_{j,k'}$, for all $k'\in \{1,\ldots, m\}$, must all equal $\eta_\alpha$. This shows that $\eta$ can be written as 
\[
\eta=\eta'+\lambda\eta_\alpha z_j
\]
for some $\lambda\neq 0$ and $\eta'$ orthogonal to $z_j$. As $\eta\in\mathrm{ran}(p_n)^\perp$, it is orthogonal to $z_j$ and therefore $\eta_\alpha=0$. This shows that $|S_\alpha|\geq 2$ as desired.

Let $\mathcal A$ denote the set of all subsets of $D_n$ with exactly $m/2$ elements in each row. In what follows, we will average over all $A\in \mathcal A$. Notice first that each $A\in \mathcal A$ is the image of $A_n $ under a row permutation in $S_{\mathrm{row}}(D_n)$. Since $\eta$ is invariant under these permutations,
\[\|a_n\eta\|=\|a_{n,A}\eta\|\ \text{ for all }\ A\in \mathcal A.\] Therefore, using Parseval's identity and \eqref{Eq.anAchi.formula}, we have 
\begin{align*}
\norm{a_n\eta}^2& =\mathbb E_A\norm{a_{n,A}\eta}^2\\
& =\mathbb E_A\left\|\sum_\alpha \eta_\alpha a_{{n,A}}\chi_\alpha\right\|^2\\
&=\mathbb E_A \sum_\alpha |\eta_\alpha|^2 [S_\alpha\subseteq A]\\
&=\sum_\alpha |\eta_\alpha|^2 \mathbb P_A( S_\alpha\subseteq A),
\end{align*}
where $[S_\alpha\subseteq A]$ is the indicator of the event $S_\alpha\subseteq A$ (i.e., it is $1$ if $S_\alpha\subseteq A $ and zero otherwise), and $\mathbb E_A$ and $\mathbb P_A$ refer to $A$ uniformly distributed in $\mathcal A$.

Notice that $\mathbb P_A( S_\alpha\subseteq A)\leq 1/4$ whenever $\eta_\alpha\neq 0$. Indeed, as $S_\alpha$ has at least two elements, say $(j,k)$ and $(j',k')$, we have that 
\[
\mathbb P_A( S_\alpha\subseteq A)\leq \mathbb P_A( (j,k),(j',k')\in A).
\]
If $j\neq j'$, it is clear that $ \mathbb P_A( (j,k),(j',k')\in A)$ is $1/4$. On the other hand, if $j=j'$, then $\mathbb P_A( (j,k),(j',k')\in A)$ is $\frac{1}{2}\frac{m/2-1}{m-1}$, which is at most $1/4$. 
Therefore, 
\begin{align*}
\norm{a_n\eta}^2\leq \frac{1}{4}\|\eta\|^2.
\end{align*}
As $\|\eta\|\leq \|\xi\|$, we conclude that 
\[
\langle c_n\xi,\xi\rangle=2\|a_nb_nq_n\xi\|^2\leq \frac{1}{2}\|\xi\|^2.
\]
As $\xi$ was arbitrary, this shows that $\|c_n(1-p_n)\|\leq 1/2$.
\end{proof}
Claim~\ref{Claimcestimate} and the paragraph preceding it show that 
\begin{equation}\label{Eq.ckpn2k}\|c^k_n-p_n\|\leq 2^{-k}\ \text{ for all }\ k\in\N.\end{equation}

We are now ready to finish the proof. As $\SOTh\sum_nb_n$ and $\SOTh\sum_na_n$ are SOT-sums of averaging projections with respect to partitions of $X$ compatible with $(X_n)_n$, Lemma \ref{lem:averaging} guarantees that 
\[
b=\SOTh\sum_nb_n \text{ and }\ a=\SOTh\sum_na_{n}
\]
are in $\cstu(X,\cE)$. Also, each $q_n$ is a projection in $\cB(\ell_2(X_n))$ whose rows and columns have at most $4$ nonzero elements, and the same holds for 
\[
q=\SOTh\sum_nq_n.
\]
As $q\in \prod_n\cB(\ell_2(X_n))$, $q\in\cstu(X,\cE)$, and therefore, 
\[
c=\SOTh\sum_nc_n=2qbabq\in \cstu(X,\cE).
\]
By \eqref{Eq.ckpn2k} we have that 
\[
\|c^k-p\|=\sup_{n}\|c_n^k-p_n\|\leq \frac{1}{2^k},
\]
and consequently $p\in \cstu(X,\cE)$. To conclude, notice that $p$ is a ghost by Lemma~\ref{lem:projectionsghosts}.
\end{proof}

 Our goal is now to show that, if $(m_n)_n$ is a sequence of even numbers converging to infinity sufficiently fast, then the block algebra 
\[
\prod_np_n\mathcal B(\ell_2(X_n))p_n,
\]
where $X_n=X_{n,m_n}$ and $p_n=p_{n,m_n}$, is contained in $\cstu(\bigsqcup_nX_n,\mathcal E_{\max,(X_n)_n})$.  We start by stating our main technical lemma, focusing on approximating certain unitaries by permutations obtained by the Central Limit Theorem. For $n,m\in\N$ and $x\in X_{n,m}$, we define a vector $z(x)$ in $\C^n$ as 
\begin{equation}\label{Eq.def.vector.zx}
z(x)=(z_1(x),\ldots,z_n(x)),
\end{equation}
where each $z_j$ is given as in \eqref{Eq.formula.z_j}. 

\begin{lemma}\label{lem:matching}
Let $n\in\N$ and $\eps>0$. There is $m_0\in\N$ such that, for all $m\geq m_0$ and all unitaries $w$ in $\mathrm M_n(\C)$, there is a permutation $\sigma$ of $X_{n,m}$ such that 
\[
\sum_{x\in X_{n,m}}\|z(\sigma x)-wz(x)\|^2<\eps^2.
\]
\end{lemma}

We postpone the proof of Lemma \ref{lem:matching} to later and first show how this lemma can be used to obtain Theorem \ref{thm:main}.
 
\begin{proof}[Proof of Theorem \ref{thm:main}]
For each $n,m\in\N$, let $X_{n,m}$ and $p_{n,m}$ be as above (see \eqref{Eq.def.DnmXnm}). For each $n\in\N$, use Lemma \ref{lem:matching} to choose an even $m_n$ such that its conclusion holds with $\eps=1/n$. As the sets $(X_n)_n$ in the statement of the theorem satisfy $\lim_n|X_n|=\infty$, by passing to a subsequence and taking subsets, there is no loss of generality in assuming that 
\[
X_n=X_{n,m_n},\quad X=\bigsqcup_nX_n,\quad\text{and}\quad\mathcal E=\cE_{\max,(X_n)_n}.
\]
As in the proof of Lemma \ref{lem:projections}, let also 
\[
p_n=p_{n,m_n}\ \text{and}\ p=\SOTh\sum_np_n.
\]
So Lemma \ref{lem:projections} gives that $p\in\cstu(X,\mathcal E)$. As each $p_n$ has rank $n$, each $p_n\cB(\ell_2(X_n))p_n$ is isomorphic to $\mathrm M_n(\C)$. Therefore, it is enough to show that 
\[
\prod_n p_n\cB(\ell_2(X_n))p_n\subseteq \cstu(X,\cE).
\]
As unital \cstar-algebras are spanned by their unitaries, it is enough to show that $\cstu(X,\cE)$ contains all unitaries in $\prod_n p_n\cB(\ell_2(X_n))p_n$.

Fix a unitary $u$ in $\prod_n p_n\cB(\ell_2(X_n))p_n$ and write it as $u=\SOTh\sum_nu_n$ where $u_n\in\mathcal U(p_n\cB(\ell_2(X_n))p_n)$ for all $n$.

\begin{claim}
There is a sequence $(v_n)_n$ such that 
\begin{enumerate}
\item each $v_n$ is in $\cB(\ell_2(X_n))$,
\item $\|v_np_n-u_n\|\leq 1/n$, and 
\item $v=\SOTh\sum_nv_n$ is in $ \cstu(X,\cE)$.
\end{enumerate} 
\end{claim}

\begin{proof}
Fix $n\in\N$ and let $z_{1},\ldots,z_{n}$ be the orthonormal vectors defining $p_n$ as in \eqref{Eq.formula.z_j}. We define a unitary $w_n$ in $\cB(\C^n)$ as follows. Let $(e_j)_{j=1}^n$ denote the canonical orthonormal basis of $\C^n$ and define 
\[
\langle w_ne_\ell,e_j\rangle=\langle u_nz_j,z_\ell \rangle \ \text{ for all }\ j,\ell\in\{1,\ldots, n\}.\]
In words, considering the $n$-by-$n$ matrix representation of $w_n$ with respect to the orthonormal basis $(e_j)_j$ of $\C^n$ and the $n$-by-$n$ matrix of $u_n$ with respect to the orthonormal basis $(z_j)_j$ of $\mathrm{ran}(p_n)$, $w_n$ is the transpose of $u_n$. As $u_n$ is a unitary, so is $w_n$. Moreover, we have 
\begin{equation}\label{Eq.unwn.relation}
u_nz_{j}=\sum_{\ell=1}^n\langle w_ne_\ell,e_j\rangle z_{\ell} \quad\text{for all }j\in\{1,\ldots,n\}.
\end{equation}

For each $x\in X_n$, let $z(x)$ be as in \eqref{Eq.def.vector.zx}. By our choice of $m_n$, Lemma \ref{lem:matching} gives 
a permutation $\sigma_n$ of $X_n$ such that
\[
\sum_{x\in X_n}\|z(\sigma_n x)-w_nz(x)\|^2<\frac1{n^2}.
\]
Let $v_n\in\cB(\ell_2(X_n))$ be the permutation unitary given by $\sigma_n^{-1}$, i.e., $v_n\delta_x=\delta_{\sigma_n^{-1}(x)}$ for all $x\in X_n$. So, 
\begin{equation}\label{Eq.vnonz_j.1}(v_nz_j)(x)=z_j(\sigma_n(x))\ \text{ for all }\ x\in X_n.
\end{equation}
We now estimate $\|v_np_n-u_n\|$. As both $v_np_n$ and $u_n$ vanish on $\mathrm{ran}(p_n)^\perp$, we can focus on vectors in $\mathrm{ran}(p_n)$. Let $\xi=\sum_{j=1}^n\lambda_jz_{j}\in\ran(p_n)$. Then, by \eqref{Eq.unwn.relation}, \eqref{Eq.vnonz_j.1}, and Cauchy--Schwarz, we have 
\begin{align*}
\|(v_np_n-u_n)\xi\|^2&=\|(v_n-u_n)\xi\|^2
=\sum_{x\in X_n}\left|\sum_{j=1}^n\lambda_j \bigl(z_{j}(\sigma_n x)-(w_nz(x))_j\bigr)\right|^2\\
&\leq\left(\sum_{j=1}^n|\lambda_j|^2\right) \sum_{x\in X_n}\|z(\sigma_n x)-w_nz(x)\|^2\leq\frac1{n^2}\|\xi\|^2.
\end{align*}
Therefore
\[
\|v_np_n-u_n\|\leq\frac1n.
\]
Let now 
\[
v=\SOTh\sum_nv_n.
\]
Since each $v_n$ is the partial isometry given by a permutation of $X_n$, its rows and columns have exactly one nonzero entry, so the support of $v$ is contained in $\bigsqcup_nX_n\times X_n$ and, moreover, $v\in \cstu(X,\cE)$.
\end{proof}

Letting $(v_n)_n$ and $v$ be as in the previous claim, it is immediate that $vp-u$ is in $\cstu(X,\cE)$. Indeed, since each $X_n$ is finite, each 
\[
d_N=\sum_{n=1}^N(v_np_n-u_n)
\]
has finite support in $\bigsqcup_nX_n\times X_n$, and is therefore in $\cstu(X,\cE)$. As 
\[
\|vp-u-d_N\|=\sup_{n>N}\|v_np_n-u_n\|\leq \frac{1}{N+1},
\]
for all $N\in\N$, 
\[
vp-u=\lim_Nd_N\in \cstu(X,\cE).
\]
Hence, as both $v$ and $p$ are in $\cstu(X,\cE)$, we conclude that so is $u$. 
\end{proof}

We now prove Lemma \ref{lem:matching}. The main ingredient of the proof is a standard consequence of the Central Limit Theorem. We provide all necessary citations within its proof. 

\begin{proof}[Proof of Lemma \ref{lem:matching}]
Fix $n\in\N$ and $\eps>0$. For the probabilistic part of the proof, it is convenient to rescale the vectors $z_j$ in \eqref{Eq.formula.z_j}. Precisely, for each $j\in\{1,\ldots, n\}$ and $x\in X_{n,m}$, let
\[
\zeta_j(x)=2^{nm}\,z_j(x) =\frac1{\sqrt m}\sum_{k=1}^m x_{j,k} \quad\text{and}\quad \zeta(x)=(\zeta_1(x),\ldots,\zeta_n(x)).
\]
All expectations in this proof are taken with respect to the uniform probability measure on $X_{n,m}$. In particular, for every permutation $\sigma$ of $X_{n,m}$,
\begin{equation}\label{eq:matching-rescaling}
\sum_{x\in X_{n,m}}\|z(\sigma x)-wz(x)\|^2 =\frac1{|X_{n,m}|}\sum_{x\in X_{n,m}}\|\zeta(\sigma x)-w\zeta(x)\|^2.
\end{equation}
Define
\[
d_m(w)=\min_{\sigma\in{S}(X_{n,m})} \left(\frac1{|X_{n,m}|}\sum_{x\in X_{n,m}} \|\zeta(\sigma x)-w\zeta(x)\|^2\right)^{1/2},
\]
where $S(X_{n,m})$ denotes the set of permutations of $X_{n,m}$. We need to show that 
\[
\lim_{m}\sup_{w\in \cB(\C^n)\text{ unitary}}d_m(w)=0.
\]
We start by noticing that it is enough to prove this for a single arbitrary unitary $w$ in $\cB(\C^n)$. Indeed, since $(z_j)_j$ are orthonormal, it follows that 
\[
\mathbb E\|\zeta\|^2=4^{nm}\mathbb E\|z\|^2=n.
\]
This together with the triangle inequality gives that 
\begin{align*}|d_m(w)-d_m(w')|^2&\leq  \frac1{|X_{n,m}|}\sum_{x\in X_{n,m}}\| w\zeta(x)-w'\zeta(x)\|^2\\
&\leq n\|w-w'\|^2\end{align*}
for all unitaries $w,w'\in \cB(\C^n)$. Therefore, as the set of all unitaries in $\cB(\C^n)$ is totally bounded, a simple approximation argument allows us to restrict ourselves to a single such $w$. Fix such $w$ and let us show that there is $m_0$ such that for all $m\geq m_0$, there is a permutation $\sigma$ of $X_{n,m}$ such that 
\begin{equation}\label{Eq.su.to.estimate.}
\frac{1}{|X_{n,m}|} \sum_{x\in X_{n,m}}\|\zeta(\sigma x)-w\zeta(x)\|^2<\eps^2.
\end{equation}

Let $\gamma_n$ be the Gaussian probability measure on $\C^n$ with density $\pi^{-n}e^{-\|v\|^2}$ with respect to Lebesgue measure. Under the uniform probability measure on $X_{n,m}$, the columns of $x$ are independent and identically distributed random vectors in $\C^n\cong\er^{2n}$, with mean zero and real covariance matrix $\frac12 I_{2n}$. Since $\zeta(x)$ is their sum divided by $\sqrt m$, the multivariate Central Limit Theorem (see \cite[Theorem 3.10.7]{Durrett2019BookProb}) implies that its distribution converges weakly to $\gamma_n$. The same holds for $w\zeta(x)$: the transformed columns are again independent and identically distributed, with mean zero and covariance $\frac{1}{2} I_{2n}$, because $w$ is orthogonal as a real linear map.

In what follows, a \emph{box} in $\C^n\cong \R^{2n}$ means a product of $2n$ real intervals whose endpoints may or may not be included --- this last condition is simply so we can partition a given box into \emph{disjoint} smaller boxes. As the $\gamma_n$-measure of the boundary of every box is zero, \cite[Theorem 3.10.1(v)]{Durrett2019BookProb} gives that 
\begin{equation}\label{eq:box-convergence} \frac{|\{x\in X_{n,m}\mid \zeta(x)\in Q\}|}{|X_{n,m}|}\underset{m}{\longrightarrow}\gamma_n(Q)
\end{equation}
and 
\begin{equation}\label{eq:box-convergence.2} \frac{|\{x\in X_{n,m}\mid w\zeta(x)\in Q\}|}{|X_{n,m}|}\underset{m}{\longrightarrow}\gamma_n(Q).
\end{equation}
In order to estimate the sum in \eqref{Eq.su.to.estimate.}, we will use \eqref{eq:box-convergence} and \eqref{eq:box-convergence.2} to match elements whose images lie in the same small box. The remaining elements will be matched arbitrarily, and a fourth-moment estimate will control their contribution.

Fix a small $h>0$ and $R>0$. Partition the cube $K=[-R,R]^{2n}$ into finitely many disjoint boxes $Q_1,\ldots,Q_L$ of diameter at most $h$. For each $i\in\{1,\ldots,L\}$, let
\[
A_i=\{y\in X_{n,m}\mid \zeta(y)\in Q_i\} \ \text{ and }\ B_i=\{x\in X_{n,m}\mid w\zeta(x)\in Q_i\}.
\]
Choose subsets $A'_i\subseteq A_i$ and $B'_i\subseteq B_i$ of cardinality $\min\{|A_i|,|B_i|\}$ and a bijection from $B'_i$ onto $A'_i$. Since both the $A_i$'s and the $B_i$'s are pairwise disjoint, these bijections define a bijection from $\bigcup_i B'_i$ onto $\bigcup_i A'_i$. Extend it arbitrarily to a permutation $\sigma$ of $X_{n,m}$. Clearly, 
\[
\|\zeta(\sigma x)-w\zeta(x)\|\leq h \quad\text{for all }x\in\bigcup_i B'_i.
\]

In order to deal with the elements of $X_{n,m}$ which are not in $\bigcup_i B'_i$, let \[E_m=X_{n,m}\setminus\bigsqcup_i B'_i\ \text{ and }\ \rho_m=|E_m|/|X_{n,m}|.\] By \eqref{eq:box-convergence} and \eqref{eq:box-convergence.2},
\begin{equation}\label{eq:unmatched-fraction}
\rho_m=1-\sum_{i=1}^L\min\left\{\frac{|A_i|}{|X_{n,m}|},\frac{|B_i|}{|X_{n,m}|}\right\} \underset{m}{\longrightarrow} 1-\gamma_n(K).
\end{equation}
Notice also that $\sigma(E_m)=X_{n,m}\setminus\bigsqcup_i A'_i$ has cardinality $\rho_m|X_{n,m}|$.

Let us now estimate the contribution of $E_m$ to the sum \eqref{Eq.su.to.estimate.}. Standard computations give that 
\[
\mathbb E|\zeta_j|^2=1\quad\text{and}\quad \mathbb E|\zeta_j|^4=\frac{m+2m(m-1)}{m^2}=2-\frac1m.
\]
Therefore,
\[
\mathbb E\|\zeta\|^4 =\sum_{j=1}^n\mathbb E|\zeta_j|^4 +\sum_{j\neq k}\mathbb E|\zeta_j|^2\mathbb E|\zeta_k|^2 =n(n+1)-\frac nm\leq n(n+1),
\]
hence, for every $E\subseteq X_{n,m}$, Cauchy--Schwarz gives
\begin{align}\label{eq:small-subset-moment}
\frac1{|X_{n,m}|}\sum_{x\in E}\|\zeta(x)\|^2
&\leq \left(\frac1{|X_{n,m}|}\sum_{x\in X_{n,m}}\|\zeta(x)\|^4\right)^{1/2} \left(\frac{|E|}{|X_{n,m}|}\right)^{1/2} \\
&\leq\sqrt{n(n+1)\frac{|E|}{|X_{n,m}|}}.\notag
\end{align}
Applying \eqref{eq:small-subset-moment} to $E_m$ and $\sigma(E_m)$, and using that $w$ preserves norms, we obtain
\begin{align*}
d_m(w)^2
&\leq\frac1{|X_{n,m}|}\sum_{x\in X_{n,m}} \|\zeta(\sigma x)-w\zeta(x)\|^2\\
&\leq h^2+\frac2{|X_{n,m}|}\sum_{x\in E_m} \left(\|\zeta(\sigma x)\|^2+\|\zeta(x)\|^2\right)\\
&\leq h^2+4\sqrt{n(n+1)\rho_m}.
\end{align*}
Together with \eqref{eq:unmatched-fraction}, this implies that
\[
\limsup_{m\to\infty}d_m(w)^2
 \leq h^2+4\sqrt{n(n+1)(1-\gamma_n(K))}.
\]
For $R$ large, $1-\gamma_n(K)$ can be as close to $0$ as we want. Therefore, as $h$ was arbitrary, this shows that $d_m(w)\to 0$ as $m\to \infty$.
\end{proof}
\begin{remark}\label{Rem.Omega}
The choice of the group $\Omega$ of fourth roots of unity, rather than the simpler $\{1,-1\}$, is dictated by Lemma~\ref{lem:matching} alone. Indeed, Lemmas~\ref{lem:projectionsghosts} and~\ref{lem:projections} remain valid, with the same proofs, if $\Omega$ is replaced by $\{1,-1\}$: one takes for $q_n$ the projection onto the odd vectors, i.e., those satisfying $\xi_{-x}=-\xi_x$, and Equation~\ref{Eq.mod.4} becomes a congruence modulo~$2$. Lemma~\ref{lem:matching}, on the other hand, fails in this setting. With signs, $\zeta(x)\in\mathbb{R}^n$ for all $x\in X_{n,m}$, so for the unitary $w=i\,\mathrm{Id}$ we have
\[
\|\zeta(\sigma x)-w\zeta(x)\|^2=\|\zeta(\sigma x)\|^2+\|\zeta(x)\|^2
\]
for every $x\in X_{n,m}$ and every permutation $\sigma$ of $X_{n,m}$; by Equation~\ref{eq:matching-rescaling}, this gives $\sum_{x\in X_{n,m}}\|z(\sigma x)-wz(x)\|^2=2n$, regardless of $m$ and $\sigma$. The reason is that, with signs, the limit distribution given by the Central Limit Theorem is the standard Gaussian measure on $\mathbb{R}^n$, which is invariant under the orthogonal group only; accordingly, the proof of Lemma~\ref{lem:matching} goes through only for real orthogonal $w$. For $\omega$ uniformly distributed in $\Omega$ we have $\mathbb{E}[\omega^2]=0$, and this is precisely what makes the real covariance matrix of the columns of $x$ equal to $\frac{1}{2}I_{2n}$, so that the limit is the complex Gaussian measure $\gamma_n$, which is invariant under all unitaries of $\mathrm{M}_n(\mathbb{C})$. The same holds for the group of $N$-th roots of unity for any $N\geq 3$, and fails exactly for $N=2$.
\end{remark}

\subsection{How many entourages are needed for $\prod_n\mathrm M_n(\C)$ to embed into $\cstu(X,\cE)$?}
We will now show that if $\prod_n\mathrm M_n(\C)$ embeds into $\cstu(X,\cE)$, then $\cE$ cannot be generated by fewer than $2^{\aleph_0}$ elements (Theorem \ref{thm:how.many.entourages.needed}). We start with a simple lemma, which follows from the fact that Clifford algebras of arbitrarily large dimension embed into matrix algebras. One can extract a proof from standard references on Clifford algebras (e.g., \cite[\S15]{Porteous.1995} or \cite[\S I.5]{LawsonMichelsohn.Spin}), but we provide a short proof for convenience. 

\begin{lemma}\label{Lem.anticommuting.fam}
Let $k\in\N$. There are self-adjoint unitaries $u_1,\ldots, u_k\in \mathrm M_{2^k}(\C)$ such that $u_iu_j=-u_ju_i$ for distinct $i,j\leq k$, and for every $A\subseteq \{1,\ldots,k\}$ we have that 
\[
\left\|\sum_{j\in A}u_j\otimes u_j\right\|=|A|.
\]
\end{lemma}

\begin{proof}
Let $\mathrm{Id}$ be the identity in $\mathrm M_2(\C)$ and define 
\[
a := \begin{pmatrix}
1 & 0 \\ 0 & -1
\end{pmatrix},\qquad \text{ and }
b := \begin{pmatrix}
0 & 1 \\ 1 & 0
\end{pmatrix}.
\]
For each $j\leq k$, let 
\[
u_j := a^{\otimes (j-1)} \otimes b \otimes \mathrm{Id}^{\otimes (k- j)} \in \mathrm M_{2^k}(\C).
\]
A straightforward computation shows that  $u_1,\ldots, u_k$ are self-adjoint anticommuting unitaries.
Fix now $A\subseteq \{1,\ldots,k\}$. It is clear that $\|\sum_{j\in A}u_j\otimes u_j\|\leq|A|$; for the reverse inequality, let $(e_i)_{i\leq 2^k}$ denote the canonical orthonormal basis of $\C^{2^k}$ and consider the unit vector
\[
\xi=\frac{1}{\sqrt{2^k}}\sum_{i\leq 2^k}e_i\otimes e_i\in \C^{2^k}\otimes\C^{2^k}.
\]
Note that $(u_j\otimes u_j)\xi=\xi$. Indeed, this is true for every unitary with real entries with respect to $(e_i)_{i\leq 2^k}$, as if $u=(u_{\ell,\ell'})_{\ell,\ell'\leq 2^k}$ then 
\begin{align*} 
(u \otimes u) \xi &= \frac{1}{\sqrt{2^k}} \sum_{i\leq 2^k} ue_i \otimes u e_i\\&= \frac{1}{\sqrt{2^k}} \sum_{i\leq 2^k} \left( \sum_{\ell\leq 2^k} u_{\ell,i}e_\ell \right) \otimes \left( \sum_{\ell'\leq 2^k} u_{\ell',i}e_{\ell'} \right)\\
&= \frac{1}{\sqrt{2^k}} \sum_{\ell,\ell'\leq 2^k} \left( \sum_{i\leq 2^k} u_{\ell,i}u_{\ell',i} \right) (e_\ell \otimes e_{\ell'})\\
&= \xi .
\end{align*}
This implies that $(\sum_{j\in A}u_j\otimes u_j)\xi=|A|\xi$, as required.
\end{proof}

\begin{proof}[Proof of Theorem \ref{thm:how.many.entourages.needed}]
Let $\Phi\colon\prod_n\mathrm M_n(\C)\to\cstu(X,\mathcal E)$ be an embedding. The idea is to sharpen \cite[Lemma 1]{Ozawa2023JEMS} by constructing a family  $(b(t))_{t\in 2^\N}$ in $\cstu(X,\cE)$ such that for each $E\in \cE$ an operator whose support is contained in $E$ can only approximate finitely many of these unitaries, up to some fixed tolerance. 

The construction of $(b(t))_{t\in 2^\N}$ goes as follows. For each $k\in\N$, let $n_k=2^{2^k}$, and let 
\[
\mathrm M=\prod_k\mathrm M_{n_k}(\C).
\]
Use Lemma \ref{Lem.anticommuting.fam} to pick $2^k$ anticommuting self-adjoint unitaries $\{u_s\mid s\in 2^k\}$ in $\mathrm M_{n_k}(\C)$. For each $t\in 2^\N$ and $k\in\N$, let $t{|k}\in 2^k$ denote the initial segment of $t$ of length $k$, and define $a(t)=(a(t)_k)_k\in \mathrm M$ by letting 
\[
a(t)_k=u_{t{| k}}\ \text{ for all } \ k\in\N.
\]
We identify $\mathrm M$ with a corner of $\prod_n\mathrm M_n(\C)$ by extension by zero. In the corner with unit $\Phi(1_{\mathrm M})$, let 
\[
b(t)=\Phi(a(t)).
\]
Since $\Phi\otimes \mathrm{Id}_{\mathrm M_{n_k}}$ is isometric, by the second part of Lemma~\ref{Lem.anticommuting.fam} for every $k\in\N$ and $t_1,\ldots,t_m$ where $t_1|k, \dots, t_m|k$ are distinct we have that 
\[
\left\|\sum_{j\leq m}b(t_j) \otimes u_{{t_{j}|k}}\right\|=\left\|\sum_{j\leq m}a(t_j) \otimes u_{{t_{j}|k}}\right\|=m,
\]
where the norms are taken in $\cstu(X,\cE)\otimes \mathrm M_{n_k}(\C)$ and $\mathrm M\otimes \mathrm M_{n_k}(\C)$ respectively. For $E \in \cE$, define
\[
K_E:=\left\{t\in 2^\N\mid \exists c\in \cstu(X,\cE) \text{ with } \supp(c)\subseteq E\text{ and }\|b(t)-c\|\leq \frac{1}{3}\right\}.
\]
\begin{claim}\label{claim:notenough}
If each $K_E$ is finite, then any generating set for $\cE$ has cardinality at least  $2^{\aleph_0}$.
\end{claim}
\begin{proof}
Let $\cF\subseteq \cE$ be a generating subset for $\cE$. Let $\cF'$ be the  saturation of $\cF\cup\{\Delta_X\}$ by finite unions, compositions, and inverses of its own elements. So, $\cF'$ has cardinality at most  $\max\{|\cF|,\aleph_0\}$ and $\cF'$ is cofinal in $\cE$ with respect to inclusion.

Note that if $E\subseteq E'$ then $K_E\subseteq K_{E'}$. Hence, since $2^{\NN}=\bigcup_{E\in\mathcal E}K_E$, we have that  $2^{\NN}=\bigcup_{F\in\mathcal F'}K_F$. If each $K_F$ is finite, then \[2^{\aleph_0}=\left|\bigcup_{F\in\mathcal F'}K_F\right|\leq \max\{ |\mathcal F'|,\aleph_0\}.\] So,  $|\mathcal F'|\geq 2^{\aleph_0}$ and hence $|\mathcal F|\geq 2^{\aleph_0}$.
\end{proof}
It remains to prove that each $K_E$ is finite. Fix $E\in\mathcal E$, and let $N$ be the width of $E$, that is, the least integer such that all rows and columns of $E$ have at most $N$ elements. We will prove that $K_E$ has size at most $8N^2$. For this, pick $m$ many different elements of $K_E$, say $t_1, t_2, \dots, t_m \in K_E$. Let $k\in\mathbb N$ be such that $t_1|k,\ldots, t_m|k$ are distinct. Pick operators $d_1,\ldots, d_m$ in $\cstu(X,\cE)$ with support in $E$ witnessing that $t_j\in K_E$. To simplify notation, for each $j\leq m$, let 
\[
v_j=u_{t_j|k} \text{ and }w=\sum_{j=1}^m d_j \otimes v_j.
\]
\begin{claim}\label{claim:counting}
We have that $\frac{2m}{3} \leq \|w\| \leq \frac{4N}{3}\sqrt{2m}$, and consequently $m\leq 8N^2$.
\end{claim}
\begin{proof}
For the lower bound, Lemma~\ref{Lem.anticommuting.fam} together with the reverse triangle inequality gives that
\[
\norm{w} \geq \norm{ \sum_{j\leq m} b(t_j) \otimes v_j }-\norm{\sum_{j\leq m} (b(t_j) - d_j) \otimes v_j} \geq m - \sum_{j\leq m} \norm{b(t_j) - d_j}\geq \frac{2m}{3}. 
\]
For the upper bound, regard $w=(w_{x,y})_{x,y\in X}$ as an $X$-by-$X$ matrix with entries in $\mathrm M_{n_k}(\C)$, where $w_{x,y} = \sum_{j\leq m} \langle d_j\delta_y, \delta_x \rangle v_j$. Since every $d_j$ is supported on $E$, we have $w_{x,y} = 0$ whenever $(x,y) \not\in E$. As the $v_j$'s are anticommuting self-adjoint unitaries, for  all $r_1,\ldots,r_m\in\R$ we have that 
\[
\left(\sum_{j\leq m}r_jv_j\right)^2=\left(\sum_{j\leq m}r_j^2\right)\mathrm{Id},
\]
and therefore for $z_1,\ldots, z_m\in \C$, by splitting into real and imaginary parts, we have
\[
\norm{\sum_{j\leq m}z_jv_j}^2\leq 2\left(\sum_{j\leq m}|z_j|^2\right).
\]
As $|\langle d_j\delta_y, \delta_x \rangle| \leq \|d_j\| \leq 4/3$, this implies
\[
\|w_{x,y}\| \leq \left(2\sum_{j=1}^m |\langle d_j\delta_y, \delta_x \rangle|^2\right)^{1/2} \leq \frac{4}{3}\sqrt{2m}.
\]
As $w$ is supported on $E$, which decomposes into at most $N$ partial bijections, we get that 
\[
\|w\|\leq N\sup_{x,y\in X}\|w_{x,y}\|
\]
(\cite[Lemma 4.27]{RoeBook}).
So, $\|w\| \leq \frac{4N}{3}\sqrt{2m}$.
\end{proof}

We have proved that $K_E$ has at most $8N^2$ elements. As $E$ is arbitrary, Claim~\ref{claim:notenough} concludes the proof.
\end{proof}

\section{Uniform Roe algebras versus quasi-local algebras}\label{S.urvsql}
This section proves that the presence of asymptotic expanders inside a u.l.f.\ coarse space forces its quasi-local algebra to be strictly larger than its uniform Roe algebra (Theorem~\ref{Thmi.Asymp.Exp.URANotQLA}). This   strengthens   \cite[Corollary C]{Ozawa2023JEMS} beyond metric spaces. \\

Let us  recall  the definition of an asymptotic expander. Before that, we need a few preparatory  definitions. Given a sequence $(X_n,d_n)_n$ of metric spaces, a metric space $(X,d)$ is called a \emph{coarse disjoint union of $(X_n)_n$} if \begin{enumerate}
\item $X=\bigsqcup_nX_n$, \item
$d\restriction X_n\times X_n=d_n$ for all $n\in\N$, and 
\item $d(X_n,X_m)\to \infty$ as $n+m\to\infty$ with $n\neq m$. 
\end{enumerate}
If we say that  $X=\bigsqcup_nX_n$ is a coarse disjoint union, it will always be implicit that $(X_n)_n$ satisfy the above. If $n\in\N$,  $A\subseteq X_n$, and $R\geq 0$, we write
\[
N_R(A)=\{x\in X_n\mid d(x,A)\leq R\},
\]
so, $n$ is implicit from the context in $N_R(A)$.

The following notion was introduced in \cite[Definition A]{LiNowakSpakulaZhang2021GGD}.

\begin{definition}\label{Definition.Asyp.Exp}
Let $X$ be a u.l.f.\ metric space which can be written as a coarse disjoint union $X=\bigsqcup_nX_n$ of nonempty finite metric spaces with $|X_n| \to \infty$ satisfying the following: for all $\eps>0$ there are $c\in (0,1)$ and $R>0$ such that for all $n\in\N$ and all $A\subseteq X_n$ we have that
\[
\eps|X_n|\leq |A|\leq \frac{1}{2}|X_n|\ \text{ implies } \ |N_R(A)|\geq (1+c)|A|.
\]
We say that $X$ is an \emph{asymptotic expander} and that $(X_n)_n$ \emph{witnesses} this. For simplicity, unless otherwise stated, whenever we say that $X=\bigsqcup_nX_n$ is an asymptotic expander, it should be understood that $(X_n)_n$ is witnessing this property of $X$.
\end{definition}

For the next theorem, recall that, for a given set $X$, 
\[\mathrm{Id}_{2,4}\colon \ell_2(X)\to \ell_4(X)\]
denotes the formal identity. So, its operator norm is $1$ but its restrictions to subspaces of $\ell_2(X)$ can have smaller norm.

\begin{theorem}\label{Thm.Projections.in.qla.with.asym.exp}
Let $X=\bigsqcup_nX_n$ be an asymptotic expander with metric $d$ and let $(V_n)_n$ be a sequence such that 
\begin{enumerate}
\item each $V_n$ is a subspace of $\ell_2(X_n)$, and
\item there is $L>0$ such that $\|\mathrm{Id}_{2,4}\restriction V_n\|\leq L/|X_n|^{1/4}$ for all $n\in\N$.
\end{enumerate}
For each $n\in\N$, let $p_n$ denote the orthogonal projection of $\ell_2(X_n)$ onto $V_n$. Then, 
\[
\prod_np_n\cB(\ell_2(X_n))p_n\subseteq \cstql(X,d).
\]
\end{theorem}

The proof of Theorem \ref{Thm.Projections.in.qla.with.asym.exp} makes use of two simple lemmas. The first of them does not involve any coarse geometry. 

\begin{lemma}\label{Lemma.Projections.Subspaces.l2}
Let $X$ be a set, $V$ be a subspace of $\ell_2(X)$, and $p$ be the orthogonal projection of $\ell_2(X)$ onto $V$. Then, for every finite $A\subseteq X$, we have 
\[
\|\chi_{A}p\|\leq |A|^{1/4}\|\mathrm{Id}_{2,4}\restriction V\|.
\]
\end{lemma}

\begin{proof}
If $V= 0$, then $p = 0$ and the result follows immediately. Otherwise we proceed as follows. For each $\xi=(\xi_x)_{x\in X}$ in $V$ with $\|\xi\|_{\ell_2(X)}=1$, Cauchy--Schwarz gives that
\begin{align*}
\norm{\chi_A\xi}^2
&=\sum_{x\in A}|\xi_x|^2\\
&\leq |A|^{1/2}\left(\sum_{x\in A}|\xi_x|^4\right)^{1/2}\\
&\leq |A|^{1/2}\|\xi\|_{\ell_4(X)}^2\\
&\leq |A|^{1/2}\|\mathrm{Id}_{2,4}\restriction V\|^2.
\end{align*}
As $\xi$ is an arbitrary unit vector in the range of $p$, this concludes the proof.
\end{proof}

The following lemma can be obtained as an immediate consequence of \cite[Proposition 3.9 and Theorem 3.11]{LiNowakSpakulaZhang2021GGD}. As its proof is quite simple and since this is the precise point at which the geometry of asymptotic expanders plays a role, we present its proof for the reader’s convenience.
 
\begin{lemma}\label{lem:expansion}
Let $X=\bigsqcup_nX_n$ be an asymptotic expander. For every $\eps>0$ there is $S>0$ with the following property: for all $n\in\N$ and all $A,B\subseteq X_n$ with $\min\{|A|,|B|\}\geq \eps|X_n|$, we have that $d(A,B)\leq S$.
\end{lemma}
 
\begin{proof}
Fix $\eps>0$ and let $c\in (0,1)$ and $R>0$ be given by $X=\bigsqcup_nX_n$ being an asymptotic expander, i.e., 
\[
\eps|X_n|\leq |A|\leq \frac{1}{2}|X_n|\ \text{ implies } \ |N_R(A)|\geq (1+c)|A|
\]
for all $n\in\N$ and all $A\subseteq X_n$. As for each $m\in\N$ we have that 
\[N_R(N_{mR}(A))\subseteq N_{(m+1)R}(A),\]
a simple induction gives that 
\[
\eps|X_n|\leq |A|\ \text{ and }\ |N_{(m-1)R}(A)|\leq \frac{1}{2}|X_n|\ \text{ imply } \ |N_{mR}(A)|\geq (1+c)^m|A|
\]
for all $n,m\in\N$ and all $A\subseteq X_n$. Fix $m\in\N$ such that 
\[
(1+c)^m\eps> \frac{1}{2}.
\]
Then, for any $n\in\N$ and $A\subseteq X_n$, we have that 
\begin{equation}\label{Eq.lem:exp.1}
\eps|X_n|\leq |A|\ \text{ implies } \ |N_{mR}(A)|> \frac{1}{2}|X_n|.
\end{equation}

Let now $S=2mR$ and notice that this does not depend on $n\in\N$. Then, for $n\in\N$ and $A,B\subseteq X_n$ with both $|A|$ and $|B|$ at least $\eps|X_n|$, \eqref{Eq.lem:exp.1} gives 
\[
|N_{mR}(A)|> \frac{1}{2}|X_n| \ \text{ and }\ |N_{mR}(B)|>\frac{1}{2}|X_n|.
\]
Therefore, $N_{mR}(A)$ and $N_{mR}(B)$ must intersect and we have that $d(A,B)\leq S$.
\end{proof}

\begin{proof}[Proof of Theorem \ref{Thm.Projections.in.qla.with.asym.exp}]
Fix a contraction 
\[
a=\SOTh\sum_na_n\in \prod_np_n\cB(\ell_2(X_n))p_n
\]
and let us show that $a$ is quasi-local. For that, fix $\varepsilon>0$ and let $S>0$ be given by Lemma \ref{lem:expansion}. Let $A,B\subseteq X$ with $d(A,B)> S$ and let us show that $\|\chi_Aa\chi_B\|\leq L\eps^{1/4}$, where $L>0$ is given as in the statement of the theorem. Firstly, for each $n\in\N$, let 
\[
A_n=A\cap X_n\ \text{ and }\ B_n=B\cap X_n.
\]
By the definition of $a$, we have that 
\[
\|\chi_Aa\chi_B\|=\sup_n\|\chi_{A_n}a_n\chi_{B_n}\|.
\]
Moreover, as $a_n=p_na_n=a_np_n$, 
\[
\norm{\chi_{A_n}a_n\chi_{B_n}}\leq \min\{\|\chi_{A_n}a_n\|,\|a_n\chi_{B_n}\|\}\leq \min\{\|\chi_{A_n}p_n\|,\|\chi_{B_n}p_n\|\}.
\]
It is then enough to estimate the minimum of $\|\chi_{A_n}p_n\|$ and $\|\chi_{B_n}p_n\|$.

Fix $n\in\N$. By our choice of $S$, if $C,D\subseteq X_n$ are so that both $|C|$ and $|D|$ are at least $\eps|X_n|$, then $d(C,D)\leq S$. Since $d(A_n,B_n)>S$, we must have that \[\min\{|A_n|,|B_n|\}<\eps|X_n|.\]
By Lemma \ref{Lemma.Projections.Subspaces.l2} and recalling the property of $L$ given by the hypothesis, this implies that
\begin{align*} \min\{\|\chi_{A_n}p_n\|,\|\chi_{B_n}p_n\|\}&\leq \min\{|A_n|,|B_n|\}^{1/4}\|\mathrm{Id}_{2,4}\restriction V_n\|\\
&\leq (\eps|X_n|)^{1/4}\|\mathrm{Id}_{2,4}\restriction V_n\|\\
&\leq L \eps^{1/4}.
\end{align*}
As $\eps>0$ was arbitrary, this finishes the proof.
\end{proof}

We now move towards proving the following theorem, from which Theorem \ref{Thmi.Asymp.Exp.URANotQLA} will easily follow. 

\begin{theorem}\label{Thm.Main.uRaVSqla}
Let $X=\bigsqcup_nX_n$ be an asymptotic expander with metric $d$. Then there are projections $(p_n)_n$ such that 
\begin{enumerate}
\item\label{cond1Thm3.1} each $p_n\in \cB(\ell_2(X_n))$,
\item\label{cond2Thm3.1} $\lim_n\rank(p_n)=\infty$,
\item\label{cond3Thm3.1} $p=\SOTh\sum_np_n$ is a ghost projection, 
\item\label{cond4Thm3.1} $\prod_np_n\cB(\ell_2(X_n))p_n\subseteq\cstql(X,d)$,
\item\label{cond5Thm3.1} for every $a\in\cstu(X,\cE_{\max})$, $\norm{a-p}\geq 1/2$, and so $p\not\in \cstu(X,\cE_{\max})$.
\end{enumerate} In particular, $\cstu(X,d)\subsetneq\cstql(X,d)$.
\end{theorem}

\begin{proof}[Proof of Theorem~\ref{Thmi.Asymp.Exp.URANotQLA}]
Let $(Y,\mathcal E)$ be a u.l.f.\ coarse space and let $(X,d)$ be an asymptotic expander as witnessed by $(X_n)_n$. Let $f\colon X\to Y$ be an injective coarse map, and let $v\colon \ell_2(X)\to\ell_2(Y)$ be the isometry given by $v\delta_x=\delta_{f(x)}$. Since $f$ is coarse, $v$ induces an injective $^*$-homomorphism $\Phi\colon\cstql(X,d)\to\cstql(Y,\cE)$ such that $\Phi[\cstu(X,d)]\subseteq\cstu(Y,\cE)$.  

Let $p\in\cstql(X,d)$ be the projection given by Theorem~\ref{Thm.Main.uRaVSqla}, and let $p'=\Phi(p)$, so that $p'\in\cstql(Y)$. We claim that $p'\notin\cstu(Y,\cE_{\max})$. Indeed, if $a\in\mathcal B(\ell_2(Y))$ has support in $\mathcal E_{\max}$ then, since $f$ is injective, $\mathrm{supp}(v^*av)=(f\times f)^{-1}[\mathrm{supp}(a)]$ has uniformly bounded rows and columns and thus belongs to $\mathcal E_{\max}$; this implies that $v^*av\in\cstu(X,\cE_{\max})$ and thus, by Theorem~\ref{Thm.Main.uRaVSqla}, $\norm{v^*av-p}\geq 1/2$. Bringing everything together
\[
\norm{a-p'}\geq \norm{v^*(a-p')v}=\norm{v^*av-p}\geq 1/2.
\]
Since $a$ was an arbitrary operator with controlled support, this shows that $p'\notin\cstu(Y,\cE_{\max})$.
\end{proof}

Theorem \ref{Thm.Projections.in.qla.with.asym.exp} gives conditions so that certain projections belong to quasi-local algebras of asymptotic expanders. Let us  show how to add further conditions which, in addition, guarantee that these projections cannot belong to any uniform Roe algebra. Once again, our main construction will come from Fourier analysis of finite abelian groups. 

We   now define specific finite sets $(X_n)_n$ and subspaces $V_n\subseteq \ell_2(X_n)$ satisfying the conditions in Theorem \ref{Thm.Projections.in.qla.with.asym.exp} and which, moreover, give us a projection in $\cstql(X,\cE)$ which is not in $\cstu(X,\cE)$. Our motivation for this construction comes from estimates proved by Mockenhaupt and Tao in \cite{MockenhauptTao2004Duke}. More precisely, for a given odd prime $q$, the authors showed how to find subspaces $V_q$ of $\ell_2(\mathbb Z_q^2)$ for which the norm of $\mathrm{Id}_{2,4}\restriction V_q$ is at most $2^{1/4}/q^{1/2}$, which is precisely the estimate we need for Theorem \ref{Thm.Projections.in.qla.with.asym.exp}. 

Before stating the result of \cite{MockenhauptTao2004Duke} that we need, we set  some notation. Define 
\[
\mathbb P_{\mathrm{odd}}=\{q\in \N\mid q\text{ is prime and odd}\}.
\]
For each $q\in \mathbb P_{\mathrm{odd}}$, let $\Z_q$ denote the finite group of integers mod $q$ and set
\[
X_q=\Z_q^2,
\]
so $X_q$ is also a finite abelian group. Let $e_q\colon \Z_q\to \C$ be the character given by 
\[
e_q(s)=e^{2\pi is/q}\ \text{ for all }\ s\in \Z_q;
\]
so, the image of $e_q$ is the group of $q$-th roots of unity. For each $(t,s)\in X_q$, let $\xi_{q,t,s}$ be the vector in $\ell_2(X_q)$ given by 
\[
\xi_{q,t,s}(a,b)=\frac{1}{q}e_q(at+b s)\ \text{ for all }\ (a,b)\in X_q.
\]
So each $\xi_{q,t,s}$ is a normalized character on $X_q$ and $(\xi_{q,t,s})_{(t,s)\in X_q}$ form an orthonormal basis for $\ell_2(X_q)$ (see \cite[Proposition 8.55]{ODonnell2014Book}).

\begin{lemma}\emph{(\cite[Lemma 5.1]{MockenhauptTao2004Duke}).}
Let $q\in \mathbb P_{\mathrm{odd}}$ and $S\subseteq \Z_q^2$, and set 
\[
A=\max_{(a,b)\in \Z_q^2}|\{((t,s),(t',s'))\in S^2\mid (t,s)+(t',s')=(a,b)\}|.
\]
If $V$ is the subspace of $\ell_2(\Z_q^2)$ spanned by $\{\xi_{q,t,s}\mid (t,s)\in S\}$, then 
\begin{flalign*}
 && \|\mathrm{Id}_{2,4}\restriction V\|\leq \frac{A^{1/4}}{q^{1/2}}. && \qed
\end{flalign*}\label{LemmaMockenhauptTao2004Duke}
\end{lemma}

The number $A$ in Lemma \ref{LemmaMockenhauptTao2004Duke} is the maximal number of solutions in $S$ of an equation
\[
(t,s)+(t',s')=(a,b),
\]
with $(a,b)\in \Z_q^2$. Hence, we need to find appropriate subsets of $\Z_q^2$ for which $A$ is bounded uniformly in $q$. This can be done with Sidon sets. Recall:

\begin{definition} \label{Definition.Sidon}
Given a finite abelian group $(G,+)$, a subset $S\subseteq G$ is called a \emph{Sidon set} if for all $g,h,g',h'\in S$, 
\[g+h=g'+h'\text{ implies }\ \{g,h\}=\{g',h'\}.\]
\end{definition}

The following example of Sidon sets will be perfect for our setting:

\begin{example}(\cite[Example 1]{Cilleruelo2012Combinatorica}).
 For an odd prime $q$, the set 
 \[
 \{(t,t^2)\mid t\in \Z_q\}
 \]
 is a Sidon set. \label{Example.Cilleruelo2012Combinatorica}
\end{example}

We isolate the conclusion of this discussion as a corollary. For this, for each $t\in \Z_q$, let 
\[
\zeta_{q,t}:=\xi_{q,t,t^2}\text { and }V_q:=\mathrm{span}\{\zeta_{q,t}\in \ell_2(X_q)\mid t\in \Z_q\}.
\]
So, $V_q$ is a subspace of $\ell_2(X_q)$ of dimension $q$ and $(\zeta_{q,t})_{t\in \Z_q}$ is an orthonormal basis for it. If $S= \{(t,t^2)\mid t\in \Z_q\}$, then the number $A$ defined in  Lemma~\ref{LemmaMockenhauptTao2004Duke} is less than or equal to $2$, thus  Lemma~\ref{LemmaMockenhauptTao2004Duke} gives the following corollary:
\begin{corollary}
Let $q\in \mathbb P_{\mathrm{odd}}$. Then $\|\mathrm{Id}_{2,4}\restriction V_q\|\leq {2^{1/4}}/{q^{1/2}}$.\qed \label{Cor.LemmaMockenhauptTao2004Duke}
\end{corollary}

For each $q\in \mathbb P_{\mathrm{odd}}$, let $p_q$ be the orthogonal projection of $\ell_2(X_q)$ onto $V_q$. The next lemma gives us estimates for the entries of $p_q$ as an $X_q$-by-$X_q$ matrix. While this can be deduced from results in the literature, we present its simple proof for lack of a precise reference (cf.\ \cite[Equations (17) and (18)]{MockenhauptTao2004Duke}).

 \begin{lemma}\label{Lemma.entries.p_q}
Let $q\in \mathbb P_{\mathrm{odd}}$ and $X_q$ and $p_q$ be as above. Then,
\begin{enumerate}
 \item\label{Item1.Lemma.entries.p_q} $\langle p_q\delta_{(a,b)},\delta_{(a,b)}\rangle=\tfrac{1}{q}$ for all $(a,b)\in X_q$, 
 \item \label{Item2.Lemma.entries.p_q} 
 $\langle p_q\delta_{(a,b)},\delta_{(c,d)}\rangle=0$ for all distinct $(a,b),(c,d)\in X_q$ with $b=d$, and
 \item \label{Item3.Lemma.entries.p_q} $|\langle p_q\delta_{(a,b)},\delta_{(c,d)}\rangle|=\tfrac{1}{q\sqrt{q}}$ for all $(a,b),(c,d)\in X_q$ with $b\neq d$.
\end{enumerate}
 \end{lemma}
 
\begin{proof}
Notice that, for each $(a,b),(c,d)\in X_q$, we have 
\begin{equation}\label{Matrix.Entries.p}\langle p_q\delta_{(a,b)},\delta_{(c, d)}\rangle =\frac{1}{q^2}\sum_{t\in \Z_q}e_q((c-a)t+(d-b)t^2). \end{equation} This gives \eqref{Item1.Lemma.entries.p_q} immediately and, for $a\neq c$ and $b=d$, \eqref{Item2.Lemma.entries.p_q} follows from the fact that
\begin{align*}
\langle p_q\delta_{(a,b)},\delta_{(c, d)}\rangle =\frac{1}{q^2}\sum_{t\in \Z_q}e_q((c-a)t)=0.
\end{align*}
For 
\eqref{Item3.Lemma.entries.p_q}, let $\alpha=c-a$ and $\beta=d-b$; so $\beta\neq 0$. By 
\eqref{Matrix.Entries.p}, 
\begin{align*}
|\langle p_q\delta_{(a,b)},\delta_{(c, d)}\rangle |^2&=\frac{1}{q^4}\sum_{t,s\in \Z_q}e_q(\alpha(t-s)+\beta(t^2-s^2))\\
&=\frac{1}{q^4}\sum_{h,s\in \Z_q}e_q(\alpha h+\beta h^2+2\beta h s)\\
&=\frac{1}{q^4}\sum_{h\in \Z_q}e_q(\alpha h+\beta h^2)\sum_{s\in \Z_q}e_q(2\beta h s).
\end{align*}
If $h\neq 0$, then $\sum_{s\in \Z_q}e_q(2\beta h s)=0$. On the other hand, if $h=0$, $\sum_{s\in \Z_q}e_q(2\beta h s)=q$ and, as $e_q(0)=1$, we get that $ |\langle p_q\delta_{(a,b)},\delta_{(c, d)}\rangle |^2=q^{-3}$. This gives \eqref{Item3.Lemma.entries.p_q}.
\end{proof}

\begin{theorem}\label{Thm.p.notin.uRa.max}
Let $(q(n))_n$ be a sequence of odd primes such that $\lim_n q(n)=\infty$. For each $n$, let $p_n:=p_{q(n)}\in \mathcal B(\ell_2(\Z_{q(n)}^2))$ be the projection defined before Lemma~\ref{Lemma.entries.p_q} and  $X_n=\Z_{q(n)}^2$. Let $X=\bigsqcup_{n\in\N}X_n$. Then, for all infinite $L\subseteq \N$, we have that 
\[
d(p_L,\cstu(X,\mathcal E_{\max}))\geq \frac{1}{2}\ \text{ where } \ p_L=\SOTh\sum_{n\in L}p_n.
\]
\end{theorem}

\begin{proof}
Let $L\subseteq \N$ be infinite and put $p=p_L$. For each $n\in L$, let $\varphi_n,\psi_n\colon\allowbreak \cB(\ell_2(X))\to \C$ be given by 
 \[
 \varphi_n(s)=\frac{1}{q(n)}\mathrm{Tr}(p_ns)\ \text{ and } \ \psi_n(s)=\frac{1}{q(n)^2}\mathrm{Tr}(\chi_{X_n}s)
 \]
 for all $s\in \cB(\ell_2(X))$. Clearly, both $\varphi_n$ and $\psi_n$ are states and, by Lemma \ref{Lemma.entries.p_q}\eqref{Item1.Lemma.entries.p_q}, we have
 \[
 \varphi_n(p_n)=1\ \text{ and }\ \psi_n(p_n)=\frac{1}{q(n)}.
 \]
 Therefore, since $q(n)\to\infty$, 
 \begin{equation}\label{Eq.psivarphilim}
 | \varphi_n(p)-\psi_n(p)|= | \varphi_n(p_n)-\psi_n(p_n)|\underset{{\substack{n\to \infty\\n\in L}}}{\longrightarrow} 1.
 \end{equation}

Let $s\in \cstu(X,\cE_{\max})$ be an operator with support in $\mathcal E_{\max}$, and let us show that $\|p-s\|\geq \frac{1}{2}$. Since the map $s\mapsto\sum_{n\in L}\chi_{X_n}s\chi_{X_n}$ is contractive, fixes $p$, and does not enlarge supports, we can assume that 
\[
s=\SOTh\sum_{n\in L}s_n\in \prod_{n\in L}\cB(\ell_2(X_n)).
\]
 By the definition of $\cE_{\max}$, the number
 \[k=\sup_x\max\{|\supp(s)_x|,|\supp(s)^x|\}\]
 is finite.  Then, applying Lemma \ref{Lemma.entries.p_q}\eqref{Item1.Lemma.entries.p_q} once again,
 \begin{align*}
 \varphi_n&(s_n)-\psi_n(s_n)\\
 =&\frac{1}{q(n)}\sum_{(a,b)\in X_n}\sum_{(c,d)\in X_n}\langle p_n\delta_{(c,d)},\delta_{(a,b)}\rangle \langle s_n\delta_{(a,b)},\delta_{(c,d)}\rangle\\
 &-\frac{1}{q(n)^2}\sum_{ (a,b) \in X_n } \langle s_n\delta_{(a,b)},\delta_{(a,b)}\rangle\\
 =&\frac{1}{q(n)}\sum_{\substack{(a,b),(c,d)\in X_n\\ (a,b)\neq (c,d)}} \langle p_n\delta_{(c,d)},\delta_{(a,b)}\rangle \langle s_n\delta_{(a,b)},\delta_{(c,d)}\rangle.
 \end{align*}
 Hence, by items \eqref{Item2.Lemma.entries.p_q} and \eqref{Item3.Lemma.entries.p_q} of Lemma \ref{Lemma.entries.p_q} and by our choice of $k$, we have
 \begin{align*}
 | \varphi_n(s_n)-\psi_n(s_n)|&\leq 
 \frac{1}{q(n)}\sum_{\substack{(a,b),(c,d)\in X_n\\ (a,b)\neq (c,d)}}| \langle p_n\delta_{(c,d)},\delta_{(a,b)}\rangle \langle s_n\delta_{(a,b)},\delta_{(c,d)}\rangle|\\
 &\leq \frac{1}{q(n)}\sum_{\substack{(a,b),(c,d)\in X_n\\ (a,b)\neq (c,d)}} \frac{1}{q(n)\sqrt{q(n)}}| \langle s_n\delta_{(a,b)},\delta_{(c,d)}\rangle|\\
 &\leq \frac{k\|s\|}{\sqrt{q(n)}}.
 \end{align*}
 We conclude that 
\begin{equation}\label{Eq.psivarphilim.2}| \varphi_n(s)-\psi_n(s)|= | \varphi_n(s_n)-\psi_n(s_n)| \underset{n\in L}{\to} 0.
\end{equation}
As $\|\varphi_n-\psi_n\|\leq 2$, \eqref{Eq.psivarphilim} and \eqref{Eq.psivarphilim.2} give
 \begin{align*}1 &=\lim_{n\in L} |\varphi_n(p)-\psi_n(p)|\\
 &\leq\limsup_{n\in L} \left(|(\varphi_n-\psi_n)(p-s)|+|\varphi_n(s)-\psi_n(s)| \right)\\
 &\leq 2\|p-s\|.\end{align*} 
 This shows that $\|p-s\|\geq 1/2 $ as desired.
 \end{proof}

\begin{proof}
 [Proof of Theorem \ref{Thm.Main.uRaVSqla}]
Consider an asymptotic expander $X=\bigsqcup_{n}X_n$ with metric $d$. As $\lim_{n\to \infty}|X_n|=\infty$, we can assume without loss of generality that $|X_n|>36$ for all $n\in\N$. We will construct a sequence of projections satisfying conditions~\ref{cond1Thm3.1}--\ref{cond5Thm3.1}.

 Bertrand's postulate asserts that  for all natural numbers $m\geq 4$, there is a prime $p$ with $m\leq p\leq 2m-2$. Applying this    to $m=\lceil\sqrt{|X_n|}/2\rceil$, for each $n\in\N$, there is a prime $q(n)$ such that 
\begin{equation}\label{Eq.27.10.26}\frac{|X_n|}{4}\leq q(n)^2\leq |X_n|.\end{equation}

For each $n\in\N$, let $X'_n\subseteq X_n$ be a subset with $q(n)^2$ elements. Identifying each $X'_n$ with $\Z_{q(n)}^2$, we can then let $(V_{q(n)})_{n\in\N}$ and $(p_{q(n)})_{n\in\N}$ be defined as above, i.e., 
\begin{enumerate}
 \item each $V_{q(n)}$ is a subspace of $\ell_2(X_n')$ and, consequently, of $\ell_2(X_n)$, 
 \item $\dim(V_{q(n)})=q(n)$ for all $n\in\N$, 
 \item each $p_{q(n)}$ is the orthogonal projection of $\ell_2(X_n')$ onto $V_{q(n)}$, and 
 \item $\|\mathrm{Id}_{2,4}\restriction V_{q(n)}\|\leq 2^{1/4}/q(n)^{1/2}$ for all $n\in\N$ (Corollary~\ref{Cor.LemmaMockenhauptTao2004Duke}).
\end{enumerate}
Put $X' = \bigsqcup_n X_n'$.

By \eqref{Eq.27.10.26}, the last item above implies that 
\begin{equation}\label{Eq.bp.26} \|\mathrm{Id}_{2,4}\restriction V_{q(n)}\|\leq 2^{3/4}/|X_n|^{1/4}\end{equation}
for all $n\in\N$.

Define
\[
p=\SOTh\sum_{n\in\N}p_{q(n)}.
\]
By \eqref{Eq.bp.26}, the hypotheses of Theorem \ref{Thm.Projections.in.qla.with.asym.exp} apply to $(V_{q(n)})_n$. Therefore, this theorem gives that $p\in \cstql(X,d)$, and the projections $(p_{q(n)})_n$ satisfy conditions~\ref{cond1Thm3.1}--\ref{cond4Thm3.1} (note that by Lemma~\ref{Lemma.entries.p_q} all entries of $p_{q(n)}$ have modulus at most $1/q(n)$, thus, since $q(n)\to\infty$, $p$ is a ghost).

By Theorem \ref{Thm.p.notin.uRa.max}, $p=\chi_{X'}p\chi_{X'}$ has distance $\geq1/2$ from every element of $\cstu(X',\cE_{\max})$. If $s\in \cstu(X,\cE_{\max})$, then $\chi_{X'}s\chi_{X'}\in \cstu(X',\cE_{\max})$, and we have that
\[
\norm{p-s}\geq\norm{p-\chi_{X'}s\chi_{X'}}\geq 1/2,
\] 
which gives condition~\ref{cond5Thm3.1}.
\end{proof}

\bibliographystyle{amsplain}
%\bibliography{references}

\providecommand{\bysame}{\leavevmode\hbox to3em{\hrulefill}\thinspace}
\providecommand{\MR}{\relax\ifhmode\unskip\space\fi MR }
\providecommand{\MRhref}[2]{%
  \href{http://www.ams.org/mathscinet-getitem?mr=#1}{#2}
}
\providecommand{\href}[2]{#2}

\end{document}